\documentclass[12pt,reqno]{amsart}

\usepackage{amsmath,amsfonts,amssymb,amsthm,amsopn,mathrsfs,mathtools}
\usepackage{enumerate,color,graphicx,cite}
\usepackage[english]{babel}
\usepackage[left=2.9cm,right=2.9cm,top=2.8cm,bottom=2.8cm]{geometry}
\usepackage[colorlinks=true,urlcolor=blue,
citecolor=red,linkcolor=blue,linktocpage,pdfpagelabels,
bookmarksnumbered,bookmarksopen]{hyperref}

\numberwithin{equation}{section}

\newtheorem{theorem}{Theorem}[section]
\newtheorem{corollary}{Corollary}[section]
\newtheorem{proposition}{Proposition}[section]
\newtheorem{lemma}{Lemma}[section]

\theoremstyle{definition}

\theoremstyle{remark}

\title[Maximizing fractional perimeter]
{Balls maximize fractional perimeter at fixed perimeter}

\author[S.~Fan]{Song Fan}
\author[G-D.~Li]{Gui-Dong Li}
\author[J.~J.~Zhang]{Jianjun Zhang}

\address[S.~Fan]{\newline\indent School of Mathematics and Statistics
\newline\indent Guizhou University
\newline\indent Guiyang, 550025, Guizhou, PR China}
\email{\href{mailto:doraemonsong77@gmail.com}{doraemonsong77@gmail.com}}

\address[G-D.~Li]{\newline\indent School of Mathematics and Statistics
\newline\indent Guizhou University
\newline\indent Guiyang, 550025, Guizhou, PR China}
\email{\href{mailto:bestdong123@163.com}{bestdong123@163.com}}

\address[J.~J.~Zhang]{\newline\indent College of Mathematics and Statistics
\newline\indent Chongqing Jiaotong University
\newline\indent Xuefu, Nan'an, 400074, Chongqing, PR China}
\email{\href{mailto:zhangjianjun09@tsinghua.org.cn}{zhangjianjun09@tsinghua.org.cn}}

\begin{document}

\begin{abstract}
We determine the optimal constant in an isoperimetric inequality
proposed by Maz'ya. Among sets of finite
volume with prescribed positive classical perimeter, balls are the
unique maximizers of the fractional perimeter up to translations
and null sets. We also establish the sharp fractional Sobolev
inequality for functions of bounded variation and characterize
all its extremizers.


\end{abstract}
\maketitle

\section{Introduction}

The isoperimetric inequality is one of the cornerstones of modern
mathematics, with far-reaching applications in differential geometry,
partial differential equations, the calculus of variations, and
probability theory (see, for instance, \cite{Cha01,Fus04,Fus15,Oss78}).
It asserts that among all sets of prescribed volume in Euclidean space,
balls have the least perimeter. In its modern formulation due to
De Giorgi~\cite{DG58}, for every $n\ge2$ and every Lebesgue measurable set
$E\subset\mathbb{R}^n$ with $0<|E|<\infty$, one has
\begin{equation}\label{eq:iso}
 P(E)\ge n\omega_n^{1/n}|E|^{(n-1)/n},
\end{equation}
with equality if and only if $E$ agrees almost everywhere with a ball.
For $x\in\mathbb{R}^n$ and $r>0$, we write
$B(x,r)=\{y\in\mathbb{R}^n:|y-x|<r\}$. We set $B=B(0,1)$ and denote by $\omega_k$ the volume
of the unit ball in $\mathbb{R}^k$. Here $P(E)$ denotes the distributional
perimeter of $E$ in the sense of De Giorgi, defined by
\begin{equation}\label{eq:classical}
 P(E)=|D\mathbf{1}_E|(\mathbb{R}^n)
 =\sup\left\{\int_E\operatorname{div}\varphi(x)\,\mathrm{d}x\,:\,
       \varphi\in C_c^1(\mathbb{R}^n;\mathbb{R}^n),\;
       \|\varphi\|_{L^\infty(\mathbb{R}^n)}\le 1\right\}.
\end{equation}
When $E$ is a bounded open set with $C^1$ boundary, $P(E)$ coincides
with the surface area $\mathcal{H}^{n-1}(\partial E)$. 

More recently, considerable attention has been devoted to nonlocal
analogues of \eqref{eq:iso}. For $0<s<1$, the \emph{fractional perimeter
of order $s$} of a measurable set $E\subset\mathbb{R}^n$ is defined by
\begin{equation}\label{eq:perimeter}
 P_s(E)=\int_E\int_{\mathbb{R}^n\setminus E}\frac{\,\mathrm{d}y\,\mathrm{d}x}{|x-y|^{n+s}} .
\end{equation}
This functional plays a central role in the theory of nonlocal minimal
surfaces~\cite{CRS10} and interpolates between Lebesgue measure and
De Giorgi perimeter. Indeed, whenever $|E|<\infty$ and $P(E)<\infty$,
one has the endpoint limits
\begin{equation}\label{eq:endpoints}
 \lim_{s\downarrow0}sP_s(E)=n\omega_n|E|,\qquad
 \lim_{s\uparrow1}(1-s)P_s(E)=\omega_{n-1}P(E),
\end{equation}
which follow from the results of Maz'ya and Shaposhnikova \cite{MS02} as
$s\to 0^+$ and of Bourgain, Brezis and Mironescu \cite{BBM01} and D\'avila
\cite{Dav02} as $s\to 1^-$ (see also \cite{ADPM11} for the corresponding
$\Gamma$-convergence). Balls also minimize $P_s(E)$ at fixed volume.
Indeed, the rearrangement inequality of Almgren and Lieb
\cite{AL89}, together with the equality characterization of Frank and
Seiringer \cite{FS08}, yields the sharp fractional isoperimetric
inequality
\begin{equation}\label{eq:frac-iso}
 \frac{P_s(E)}{P_s(B)}
 \ge\left(\frac{|E|}{\omega_n}\right)^{(n-s)/n},
 \qquad 0<|E|<\infty,
\end{equation}
with equality if and only if $E$ agrees almost everywhere with a ball.

What is the largest possible fractional perimeter at fixed classical
perimeter? For bounded smooth domains, Maz'ya~\cite[Problem~1]{Maz18} asked for the optimal constant $C_{n,s}$ in
\begin{equation}\label{eq:mazya}
 P_s(E)\le C_{n,s}P(E)^{\frac{n-s}{n-1}}.
\end{equation}
Di Castro et~al.~\cite[Theorem~1.4 and Remark~1.5]{DNRV15}
proved that the supremum of $P_s(E)/P(E)^{(n-s)/(n-1)}$ is attained in
every dimension $n\ge 2$ and conjectured that balls are the extremizers,
that is,
\begin{equation}\label{eq:open-high-d}
  \frac{P_s(E)}{P_s(B)}
  \le \left(\frac{P(E)}{P(B)}\right)^{\frac{n-s}{n-1}},
  \qquad 0<|E|<\infty,\quad P(E)<\infty.
\end{equation}
Recently, the planar case $n=2$ of \eqref{eq:open-high-d} was settled
independently by Frank and Ivanisvili \cite{FI26} for general sets of
finite perimeter and by Lin et~al.~\cite{LYYYZ26} for bounded $C^1$ domains.

In this paper, we prove a stronger inequality that retains the volume
of $E$. Combined with the classical isoperimetric inequality
\eqref{eq:iso}, it gives \eqref{eq:open-high-d} and resolves Maz'ya's
problem in every dimension $n\ge2$.

\begin{theorem}\label{thm:main}
Let $n\ge2$ and $0<s<1$, and let $E\subset\mathbb{R}^n$ be a measurable
set satisfying $0<|E|<\infty$ and $P(E)<\infty$. Then
\begin{equation}\label{eq:mixed}
 \frac{P_s(E)}{P_s(B)}
 \le\left(\frac{|E|}{\omega_n}\right)^{(1-s)/n}\frac{P(E)}{P(B)}
 \le\left(\frac{P(E)}{P(B)}\right)^{(n-s)/(n-1)}.
\end{equation}
Equality holds in either step of \eqref{eq:mixed} if and only if
there exist $x\in\mathbb{R}^n$ and $r>0$ such that
$|E\triangle B(x,r)|=0$. In particular, the optimal constant in
\eqref{eq:mazya} is
\begin{equation}\label{eq:constant}
 C_{n,s}=
 \frac{2^{1-s}\pi^{(n-1)/2}\Gamma\big(\frac{3-s}{2}\big)}
      {s(1-s)\Gamma\big(\frac{n+2-s}{2}\big)}
 (n\omega_n)^{-(1-s)/(n-1)}.
\end{equation}
\end{theorem}

In fact, since $P(E)<\infty$ implies
$\min\{|E|,|\mathbb{R}^n\setminus E|\}<\infty$
\cite[Theorem~3.46]{AFP00} and both $P$ and $P_s$ are invariant under
complementation, inequality \eqref{eq:open-high-d} holds for every
measurable set $E\subset\mathbb{R}^n$ with $P(E)<\infty$.
Among the cases of equality in \eqref{eq:open-high-d}, the assumption
$0<|E|<\infty$ excludes only sets of perimeter zero and complements
of balls, up to null sets.

Combined with \eqref{eq:frac-iso}, Theorem~\ref{thm:main} refines
\eqref{eq:iso} for sets of finite positive volume into the sharp
two-sided inequality
\begin{equation}\label{eq:interpolation}
 \left(\frac{|E|}{\omega_n}\right)^{(n-s)/n}
 \le\frac{P_s(E)}{P_s(B)}
 \le\left(\frac{|E|}{\omega_n}\right)^{(1-s)/n}\frac{P(E)}{P(B)}
 \le\left(\frac{P(E)}{P(B)}\right)^{(n-s)/(n-1)},
\end{equation}
which recovers \eqref{eq:iso} as $s\to0^+$ by \eqref{eq:endpoints}.
In particular, when $|E|=|B|$, we obtain from \eqref{eq:interpolation}
\[
 0\le\frac{P_s(E)}{P_s(B)}-1\le\frac{P(E)}{P(B)}-1.
\]
When $P(E)=P(B)$, we have $|E|\le |B|$ by \eqref{eq:iso}. Hence
the first inequality in \eqref{eq:mixed} and the concavity of
$x\mapsto x^{(1-s)/n}$ give
\begin{equation}\label{eq:same-perimeter}
 1-\frac{P_s(E)}{P_s(B)}
 \ge1-\left(\frac{|E|}{\omega_n}\right)^{(1-s)/n}
 \ge\frac{1-s}{n}\left(1-\frac{|E|}{\omega_n}\right).
\end{equation}
Equality in either inequality in \eqref{eq:same-perimeter} holds if
and only if $E$ agrees almost everywhere with a translate of $B$.

Di Castro et~al.~\cite[Remark~1.5]{DNRV15} also conjectured that
for $0<s<t<1$ and every measurable set $E\subset\mathbb{R}^n$ with
$0<|E|<\infty$ and $P_t(E)<\infty$, one has
\begin{equation}\label{eq:two-orders}
 \left(\frac{P_s(E)}{P_s(B)}\right)^{1/(n-s)}
 \le\left(\frac{P_t(E)}{P_t(B)}\right)^{1/(n-t)},
\end{equation}
with equality only for balls up to null sets.
Alberti et~al.~\cite[Theorem~1.1]{ACMM26} proved \eqref{eq:two-orders}
for sufficiently small $C^1$ perturbations of a ball. If $P(E)<\infty$,
then \eqref{eq:endpoints} gives
\[
 \lim_{t\uparrow1}\left(\frac{P_t(E)}{P_t(B)}\right)^{1/(n-t)}
 =\left(\frac{P(E)}{P(B)}\right)^{1/(n-1)}.
\]
Thus \eqref{eq:open-high-d} is the endpoint $t=1$ of
\eqref{eq:two-orders}. The comparison for $0<s<t<1$ remains open
in general.

As shown by Maz'ya \cite[Section~6]{Maz03},
the sharp constant in \eqref{eq:mazya} also determines the optimal
constant in a fractional Sobolev inequality for smooth functions
(see also \cite[Remark~1.2]{LYYYZ26} for the planar case).
We prove the corresponding inequality on $BV(\mathbb{R}^n)$ and
characterize all cases of equality.
Recall that $BV(\mathbb{R}^n)$ consists of all real-valued functions
$f\in L^1(\mathbb{R}^n)$ whose distributional gradient $Df$ is a finite
$\mathbb{R}^n$-valued Radon measure with total variation
\[
 |Df|(\mathbb{R}^n)
 :=\sup\left\{\int_{\mathbb{R}^n} f(x)\operatorname{div}\varphi(x)\,\mathrm{d}x\,:\,
       \varphi\in C_c^1(\mathbb{R}^n;\mathbb{R}^n),\;
       \|\varphi\|_{L^\infty(\mathbb{R}^n)}\le 1\right\}
 <\infty.
\]
In particular, if $|E|<\infty$ and $P(E)<\infty$, then
$\mathbf{1}_E\in BV(\mathbb{R}^n)$ and, for every $p>0$,
\[
 |D\mathbf{1}_E|(\mathbb{R}^n)=P(E),\qquad
 \iint_{\mathbb{R}^n\times\mathbb{R}^n}
 \frac{|\mathbf{1}_E(x)-\mathbf{1}_E(y)|^p}{|x-y|^{n+s}}\,\mathrm{d}x\,\mathrm{d}y=2P_s(E).
\]
For $f\ne0$, the coarea formula makes
$P(\{f>t\})\,\mathrm{d}t/|Df|(\mathbb{R}^n)$ a probability measure
on the levels. Applying Jensen's inequality with this measure and
Theorem~\ref{thm:main} to the level sets gives the following sharp
inequality. Strict convexity will also determine all cases of equality.

\begin{corollary}\label{cor:bv}
Let $n\ge2$ and $0<s<1$. For every $f\in BV(\mathbb{R}^n)$,
\begin{equation}\label{eq:bv}
 \iint_{\mathbb{R}^n\times\mathbb{R}^n}
  \frac{|f(x)-f(y)|^{(n-s)/(n-1)}}{|x-y|^{n+s}}\,\mathrm{d}x\,\mathrm{d}y
 \le2C_{n,s}|Df|(\mathbb{R}^n)^{(n-s)/(n-1)},
\end{equation}
where $C_{n,s}$ is given by \eqref{eq:constant}. Equality holds if and only if
$f=c\mathbf{1}_{B(x,r)}$ almost everywhere for some $c\in\mathbb{R}$, $x\in\mathbb{R}^n$ and $r>0$.
\end{corollary}

In particular, \eqref{eq:bv} holds for all $f\in C_c^\infty(\mathbb{R}^n)$
with $|Df|(\mathbb{R}^n)=\|\nabla f\|_{L^1(\mathbb{R}^n)}$, and smooth
mollifications of $\mathbf{1}_{B(0,1)}$ show that the constant is already sharp
on $C_c^\infty(\mathbb{R}^n)$, where no nonzero extremizer exists.

A main difficulty in \eqref{eq:open-high-d} is that symmetrization at
fixed volume decreases both $P_s(E)$ and $P(E)$, so it gives no
direct comparison between their ratios to those of a ball. Both
planar proofs first reduce the problem to convex bodies: Frank and
Ivanisvili~\cite{FI26} reflect nonconvex parts of a Jordan domain
across supporting lines, whereas Lin et~al.~\cite{LYYYZ26} pass to
the convex hull of a connected $C^1$ domain. Already in
$\mathbb{R}^3$, however, taking the convex hull can increase the
perimeter by an arbitrarily large factor: a solid torus of major
radius $1$ and minor radius $\varepsilon\in(0,1)$ has surface area
$4\pi^2\varepsilon$, whereas its convex hull has surface area at
least $2\pi$, as seen by projection onto the plane of the central
circle. Even among convex bodies, both planar arguments rely on
two-dimensional geometry. In~\cite{FI26}, the curvature of a plane
curve enters both the Euler--Lagrange equation and the comparison
with tangent disks, while the parallel-body argument in~\cite{LYYYZ26}
uses the identity $P(K+rB)=P(K)+2\pi r$ for every planar convex body
$K$ and $r>0$; in dimension three, the surface area of $K+rB$ also
depends on the mean width of $K$.

Our proof avoids convex hulls and works directly in every dimension
$n\ge2$. For a convex body $E$, the chord-length moments of orders
$0$, $1-s$ and $1$ are proportional to $P(E)$, $P_s(E)$ and $|E|$,
respectively. Interpolation between orders $0$ and $1$ by H\"older's
inequality is strict even for a ball because its parallel chords have
different lengths, so we instead keep track of the chord-length
distribution in each direction.

For a general set $E$, a disconnected line section and an interval of
the same length can behave differently under translation. If
$F\in BV(\mathbb{R})$ is the characteristic function of a line
section, Lemma~\ref{lem:slope} gives, for every $a>0$,
\[
 \tfrac14\|F(\cdot+2a)-F\|_{L^1(\mathbb{R})}
 \le K(F,a):=\tfrac12\inf_{g\in BV(\mathbb{R})}
 \big\{\|F-g\|_{L^1(\mathbb{R})}+a|Dg|(\mathbb{R})\big\}.
\]
For a single interval of length $2b$, both sides equal $\min\{a,b\}$,
whose right derivative in $a$ is $\mathbf{1}_{\{b>a\}}$. Integrating
$\partial_a^+K(F,a)$ over parallel lines therefore extends the
distribution of chord lengths to general sets.

In each direction, we estimate the variation of $K$ across parallel
lines together with its left derivative in $a$. In
Proposition~\ref{prop:variation}, a single maximizer in the dual
formula for $K$ bounds these two terms by integrals over disjoint
parts of each line, preserving equality for the ball. For the unit
ball, the graph of the chord half-length is the upper hemisphere, and
the first variation of the normalized moment there determines the
weight for integration over scales. A comparison of two probability
densities with the same mean gives the sharp moment inequality
(Lemma~\ref{lem:height}), and averaging over all directions yields
Theorem~\ref{thm:main}.

The paper is organized as follows. In Section~\ref{sec:slices}, we
express $P_s(E)$ in terms of line sections, introduce the functional
$K$, and construct the rearranged profile. In
Section~\ref{sec:direction}, we prove the directional perimeter
estimate for parallel sections. Section~\ref{sec:hemisphere} contains
the sharp moment inequality and the computation of the spherical
average. In Section~\ref{sec:proof}, we prove Theorem~\ref{thm:main}
and Corollary~\ref{cor:bv}.

\section{Line sections and fractional perimeter}\label{sec:slices}

Throughout the paper, $n\ge2$ and $0<s<1$. We write $\mathrm{d}S(u)$
for surface measure on $\mathbb{S}^{n-1}$, so that
$|\mathbb{S}^{n-1}|=n\omega_n$. Let $E\subset\mathbb{R}^n$ be a
measurable set with $0<|E|<\infty$ and $P(E)<\infty$. Modifying $E$
on a set of measure zero if necessary, we assume that $E$ is Borel.

\subsection{The convex case and the auxiliary functional}

For $h\in\mathbb{R}^n$, by translation invariance of Lebesgue measure
we have
\begin{equation}\label{eq:loss-translation}
 \begin{aligned}
 A_E(h)
 &:=|E\setminus(E+h)|\\
 &=|E|-|E\cap(E+h)|=A_E(-h)=\frac12\|\mathbf{1}_E(\cdot+h)-\mathbf{1}_E\|_{L^1(\mathbb{R}^n)}.
 \end{aligned}
\end{equation}
Writing $y=x+ru$ with $r>0$ and $u\in\mathbb{S}^{n-1}$ in
\eqref{eq:perimeter}, by Tonelli's theorem and
\eqref{eq:loss-translation} we obtain
\begin{equation}\label{eq:slicing-radial}
 \begin{aligned}
 P_s(E)
 &=\int_E\int_{\mathbb{S}^{n-1}}\int_0^\infty
   \big(1-\mathbf{1}_E(x+ru)\big)
   \frac{\mathrm{d}r}{r^{1+s}}\,\mathrm{d}S(u)\,\mathrm{d}x\\
 &=\int_{\mathbb{S}^{n-1}}\int_0^\infty
   A_E(ru)\frac{\mathrm{d}r}{r^{1+s}}\,\mathrm{d}S(u).
 \end{aligned}
\end{equation}

Fix $u\in\mathbb{S}^{n-1}$ and set
$u^\perp=\{z\in\mathbb{R}^n:z\cdot u=0\}$. We write $\mathrm{d}z$ for
Lebesgue measure on $u^\perp$, identified with $\mathbb{R}^{n-1}$ by
an orthonormal basis. For $f=\mathbf{1}_E$, set
$f_z(\ell)=f(z+\ell u)$ for $z\in u^\perp$ and $\ell\in\mathbb{R}$.
Writing $x=z+\ell u$, by Fubini's theorem we have
\begin{equation}\label{eq:line-volume}
 |E|
 =\int_{\mathbb{R}^n}\mathbf{1}_E(x)\,\mathrm{d}x
 =\int_{u^\perp}\int_{\mathbb{R}}\mathbf{1}_E(z+\ell u)\,\mathrm{d}\ell\,\mathrm{d}z
 =\int_{u^\perp}\|f_z\|_{L^1(\mathbb{R})}\,\mathrm{d}z.
\end{equation}
Similarly, by \eqref{eq:loss-translation} and Fubini's theorem,
\begin{equation}\label{eq:line-loss}
 \begin{aligned}
 A_E(ru)
 &=\frac12\int_{\mathbb{R}^n}
   |\mathbf{1}_E(x+ru)-\mathbf{1}_E(x)|\,\mathrm{d}x\\
 &=\frac12\int_{u^\perp}\int_{\mathbb{R}}
   |\mathbf{1}_E(z+(\ell+r)u)-\mathbf{1}_E(z+\ell u)|
   \,\mathrm{d}\ell\,\mathrm{d}z\\
 &=\frac12\int_{u^\perp}
   \|f_z(\cdot+r)-f_z\|_{L^1(\mathbb{R})}\,\mathrm{d}z.
 \end{aligned}
\end{equation}
By \eqref{eq:slicing-radial}, \eqref{eq:line-loss} and Tonelli's
theorem (cf.\ Ludwig~\cite[(7)--(8)]{Lud14}),
\begin{equation}\label{eq:slicing}
 \begin{aligned}
 P_s(E)
 &=\int_{\mathbb{S}^{n-1}}\int_0^\infty
   A_E(ru)\frac{\mathrm{d}r}{r^{1+s}}\,\mathrm{d}S(u)\\
 &=\int_{\mathbb{S}^{n-1}}\int_{u^\perp}\int_0^\infty
   \frac{\|f_z(\cdot+r)-f_z\|_{L^1(\mathbb{R})}}{2r^{1+s}}
   \,\mathrm{d}r\,\mathrm{d}z\,\mathrm{d}S(u).
 \end{aligned}
\end{equation}

Since $f=\mathbf{1}_E\in BV(\mathbb{R}^n)$, we write
\[
 Df=-\nu\,|Df|,\qquad |\nu|=1
 \quad\text{for }|Df|\text{-a.e.\ }x\in\mathbb{R}^n.
\]
For $u\in\mathbb{S}^{n-1}$, set $\nu_u=\nu\cdot u$ and
$\nu_\perp=\nu-(\nu\cdot u)u$. Since
$D_u f:=u\cdot Df=-\nu_u\,|Df|$, the slicing theorem for $BV$
functions \cite[Theorem~3.103]{AFP00} gives
$f_z\in BV(\mathbb{R})$ for a.e.\ $z\in u^\perp$ and
\begin{equation}\label{eq:bv-slices}
 \int_{u^\perp}|Df_z|(\mathbb{R})\,\mathrm{d}z
 =|D_u f|(\mathbb{R}^n)
 =\int_{\mathbb{R}^n}|\nu_u|\,\mathrm{d}|Df|.
\end{equation}
For each fixed $u$, we set $f_z\equiv0$ on the exceptional null set
in $u^\perp$.

We now explain how \eqref{eq:line-volume}, \eqref{eq:slicing}
and \eqref{eq:bv-slices} relate the three quantities in
\eqref{eq:mixed} to the chord lengths of a convex body. Suppose that $E$ is the interior of a convex body. For each
$u\in\mathbb{S}^{n-1}$, let
\[
 \Omega_u:=\{z\in u^\perp:(z+\mathbb{R}u)\cap E\neq\varnothing\}
\]
be the orthogonal projection of $E$ onto $u^\perp$.
For $z\in\Omega_u$, define
\[
 b_-(z):=\inf\{\ell\in\mathbb{R}:z+\ell u\in E\},\qquad
 b_+(z):=\sup\{\ell\in\mathbb{R}:z+\ell u\in E\}.
\]
Since $E$ is open, bounded and convex,
\[
 E\cap(z+\mathbb{R}u)
 =\{z+\ell u:b_-(z)<\ell<b_+(z)\}.
\]
The segment joining $z+b_-(z)u$ and $z+b_+(z)u$ is a chord
of $E$. We denote its half-length by $b_u(z)$, so that
\begin{equation}\label{eq:chord-length}
 2b_u(z):=b_+(z)-b_-(z)
 =\mathcal{H}^1\big(E\cap(z+\mathbb{R}u)\big),
 \qquad z\in\Omega_u.
\end{equation}
For $z\in\Omega_u$, we have
\[
 f_z=\mathbf{1}_{(b_-(z),b_+(z))},\qquad
 \|f_z\|_{L^1(\mathbb{R})}=2b_u(z),\qquad
 |Df_z|(\mathbb{R})=2,
\]
whereas $f_z\equiv0$ for $z\in u^\perp\setminus\Omega_u$.
By
\eqref{eq:line-volume} and \eqref{eq:bv-slices},
\begin{equation}\label{eq:convex-projection}
 |E|=2\int_{\Omega_u} b_u(z)\,\mathrm{d}z,\qquad
 |\Omega_u|=\frac12\int_{\mathbb{R}^n}|\nu_u|\,\mathrm{d}|Df|.
\end{equation}

For $z\in\Omega_u$ and $r\ge0$, the overlap of the chord with
its translate by $ru$ has length $(2b_u(z)-r)_+$ by
\eqref{eq:chord-length}. Hence \eqref{eq:line-loss} gives
\begin{equation}\label{eq:convex-loss}
 \begin{aligned}
 A_E(ru)
 &=\frac12\int_{\Omega_u}
   \|f_z(\cdot+r)-f_z\|_{L^1(\mathbb{R})}\,\mathrm{d}z\\
 &=\int_{\Omega_u}\big(2b_u(z)-(2b_u(z)-r)_+\big)\,\mathrm{d}z
   =\int_{\Omega_u}\min\{r,2b_u(z)\}\,\mathrm{d}z.
 \end{aligned}
\end{equation}
For $\ell>0$, splitting the integral at $r=\ell$ gives
\begin{equation}\label{eq:oneinterval}
 \begin{aligned}
 \int_0^\infty\min\{r,\ell\}\frac{\mathrm{d}r}{r^{1+s}}
 &=\int_0^\ell r^{-s}\,\mathrm{d}r
   +\ell\int_\ell^\infty r^{-1-s}\,\mathrm{d}r=\frac{\ell^{1-s}}{s(1-s)}.
 \end{aligned}
\end{equation}
By \eqref{eq:convex-loss}, Tonelli's theorem and \eqref{eq:oneinterval}
with $\ell=2b_u(z)$, we have
\begin{equation}\label{eq:chord-moment}
 \begin{aligned}
 s(1-s)\int_0^\infty A_E(ru)\frac{\mathrm{d}r}{r^{1+s}}
 &=s(1-s)\int_{\Omega_u}\int_0^\infty
   \min\{r,2b_u(z)\}\frac{\mathrm{d}r}{r^{1+s}}\,\mathrm{d}z\\
 &=2^{1-s}\int_{\Omega_u} b_u(z)^{1-s}\,\mathrm{d}z.
 \end{aligned}
\end{equation}

Integrating \eqref{eq:convex-projection} and \eqref{eq:chord-moment}
over $\mathbb{S}^{n-1}$, by \eqref{eq:slicing-radial} we recover the
chord integral identities
\begin{equation}\label{eq:chord-integrals}
 \int_{\mathbb{S}^{n-1}}\int_{\Omega_u}
 (2b_u(z))^q\,\mathrm{d}z\,\mathrm{d}S(u)
 =
 \begin{cases}
  \omega_{n-1}P(E), & q=0,\\
  s(1-s)P_s(E), & q=1-s,\\
  n\omega_n|E|, & q=1.
 \end{cases}
\end{equation}
The cases $q=0$ and $q=1$ are Cauchy's surface area formula
and Crofton's volume formula, respectively
(see Lutwak et~al.~\cite{LXYZ24}).
The case $q=1-s$ was established by Qin~\cite[(1.2)]{Qin23}.
In dimension two, Lin et~al.
~\cite[Proposition~2.1 and Theorem~3.1]{LYYYZ26}
used chord lengths to obtain the sharp upper bound for  $P_s(E)$  at fixed perimeter. In arbitrary dimensions,
Liu, Lu and Sun~\cite[Corollary~8.2]{LLS26} obtained the sharp
upper bound at fixed mean width from their Brunn--Minkowski
inequality for chord integrals.

In view of \eqref{eq:chord-integrals}, for convex bodies the first
inequality in \eqref{eq:mixed} asks for the sharp upper bound on the
chord moment of order $1-s$ in terms of those of orders $0$ and $1$.
Applying H\"older's inequality in a fixed direction $u$ gives, by
\eqref{eq:convex-projection},
\begin{equation}\label{eq:chord-holder}
 \int_{\Omega_u} b_u(z)^{1-s}\,\mathrm{d}z
 \le |\Omega_u|^s
     \left(\int_{\Omega_u} b_u(z)\,\mathrm{d}z\right)^{1-s}
 =|\Omega_u|^s\left(\frac{|E|}{2}\right)^{1-s}.
\end{equation}
Equality in \eqref{eq:chord-holder} requires $b_u$ to be constant
a.e.\ on $\Omega_u$. For the unit ball $B$, however,
\[
 \Omega_u=D:=\{z\in u^\perp:|z|<1\},\qquad
 b_u(z)=\sqrt{1-|z|^2},\quad z\in D,
\]
so \eqref{eq:chord-holder} is strict in every direction, even for a
ball.

Differentiating the translation loss retains the distribution of
chord lengths. Setting $r=2a$ in \eqref{eq:convex-loss}, we have
\[
 \frac12 A_E(2au)=\int_{\Omega_u}\min\{a,b_u(z)\}\,\mathrm{d}z.
\]
We denote the right and left derivatives in $a$ by $\partial_a^+$ and
$\partial_a^-$, respectively. For $z\in\Omega_u$ and $a\ge0$,
\begin{equation}\label{eq:truncated-chord}
 \frac14\|f_z(\cdot+2a)-f_z\|_{L^1(\mathbb{R})}=\min\{a,b_u(z)\},
 \qquad
 \partial_a^+\min\{a,b_u(z)\}=\mathbf{1}_{\{b_u(z)>a\}}.
\end{equation}
Since $0\le(\min\{a+t,b_u(z)\}-\min\{a,b_u(z)\})/t\le1$ for $t>0$ and
$|\Omega_u|<\infty$, dominated convergence and
\eqref{eq:truncated-chord} give
\[
 \begin{aligned}
 \partial_a^+\left(\frac12 A_E(2au)\right)
 &=\lim_{t\downarrow0}\int_{\Omega_u}
   \frac{\min\{a+t,b_u(z)\}-\min\{a,b_u(z)\}}{t}
   \,\mathrm{d}z\\
 &=\int_{\Omega_u}\partial_a^+\min\{a,b_u(z)\}
   \,\mathrm{d}z=|\{z\in\Omega_u:b_u(z)>a\}|.
 \end{aligned}
\]
By Tonelli's theorem,
\[
 \begin{aligned}
 \int_{\Omega_u} b_u(z)^{1-s}\,\mathrm{d}z
 &=(1-s)\int_{\Omega_u}\int_0^{b_u(z)}
   a^{-s}\,\mathrm{d}a\,\mathrm{d}z\\
 &=(1-s)\int_0^\infty a^{-s}
   |\{z\in\Omega_u:b_u(z)>a\}|\,\mathrm{d}a\\
 &=(1-s)\int_0^\infty a^{-s}
   \partial_a^+\left(\frac12 A_E(2au)\right)\,\mathrm{d}a.
 \end{aligned}
\]

For a general set $E$, a line section may be disconnected, and
translating one component can bring it into another. For example, if
$I=(0,1)\cup(2,3)$, then $(0,1)+2a$ coincides with $(2,3)$ at $a=1$,
and
\begin{equation}\label{eq:two-intervals}
 \|\mathbf{1}_I(\cdot+2a)-\mathbf{1}_I\|_{L^1(\mathbb{R})}
 =\begin{cases}
   8a,&0\le a\le1/2,\\
   2,&a=1.
  \end{cases}
\end{equation}
Thus the translation difference need not be nondecreasing in $a$. We
replace it by a nondecreasing concave upper bound that is exact on
intervals, with right derivative $\tfrac12|Df_z|(\mathbb{R})$ at
zero and limit $\tfrac12\|f_z\|_{L^1(\mathbb{R})}$ at infinity so
that \eqref{eq:bv-slices} and \eqref{eq:line-volume} are preserved.

For $F\in BV(\mathbb{R})$, the translation estimate
\cite[Remark~3.25]{AFP00} and lower semicontinuity of total variation
give
\begin{equation}\label{eq:translation-limit}
 \begin{aligned}
 \frac1b\|F(\cdot+b)-F\|_{L^1(\mathbb{R})}
 &\le |DF|(\mathbb{R})\qquad(b>0),\\
 \lim_{b\downarrow0}\frac1b\|F(\cdot+b)-F\|_{L^1(\mathbb{R})}
 &=|DF|(\mathbb{R}).
 \end{aligned}
\end{equation}
For $F\in L^1(\mathbb{R})$, $g\in BV(\mathbb{R})$ and $a\ge0$, by the
triangle inequality and \eqref{eq:translation-limit} we have
\begin{equation}\label{eq:translation-competitor}
 \begin{aligned}
 \tfrac14\|F(\cdot+2a)-F\|_{L^1(\mathbb{R})}
 &\le\tfrac12\|F-g\|_{L^1(\mathbb{R})}
     +\tfrac14\|g(\cdot+2a)-g\|_{L^1(\mathbb{R})}\\
 &\le\tfrac12\big(\|F-g\|_{L^1(\mathbb{R})}+a|Dg|(\mathbb{R})\big).
 \end{aligned}
\end{equation}
We therefore define, for $F\in L^1(\mathbb{R})$ and $a\ge0$,
\begin{equation}\label{eq:K}
 K(F,a):=\tfrac12\inf_{g\in BV(\mathbb{R})}
 \big\{\|F-g\|_{L^1(\mathbb{R})}+a|Dg|(\mathbb{R})\big\}.
\end{equation}
Taking $g=0$ and $g=f_z$ in \eqref{eq:K} gives
\begin{equation}\label{eq:K-basic}
 0\le K(f_z,a)\le\tfrac12\min\{\|f_z\|_{L^1(\mathbb{R})},a|Df_z|(\mathbb{R})\}.
\end{equation}
If a section is a single interval of length $2b$, then by
\eqref{eq:truncated-chord}, \eqref{eq:translation-competitor} and
\eqref{eq:K-basic},
\begin{equation}\label{eq:K-interval}
 \min\{a,b\}=\tfrac14\|f_z(\cdot+2a)-f_z\|_{L^1(\mathbb{R})}
 \le K(f_z,a)\le\min\{a,b\}.
\end{equation}

\subsection{Scale derivatives on arbitrary sections}

Using the same competitor $g$ in \eqref{eq:K} for $F_1,F_2\in L^1(\mathbb{R})$
gives
\begin{equation}\label{eq:K-lipschitz}
 2|K(F_1,a)-K(F_2,a)|\le\|F_1-F_2\|_{L^1(\mathbb{R})}.
\end{equation}
Density of $C_c^\infty(\mathbb{R})$ in $L^1(\mathbb{R})$ gives $K(F,0)=0$.
Since $K(F,\cdot)$ is nondecreasing and concave, by
\eqref{eq:K-basic} we have
\begin{equation}\label{eq:K-secants}
 0\le\frac{K(f_z,b)-K(f_z,a)}{b-a}
 \le\frac{K(f_z,b)}{b}
 \le\tfrac12|Df_z|(\mathbb{R})
 \qquad(0\le a<b).
\end{equation}
By Fubini's theorem and separability of $L^1(\mathbb{R})$, the map
$z\mapsto f_z$ is measurable into $L^1(\mathbb{R})$, so by
\eqref{eq:K-lipschitz} and \eqref{eq:K-secants}, $(z,a)\mapsto K(f_z,a)$
is jointly measurable.

For $g\in BV(\mathbb{R})$, the truncation
$\tilde g=\max\{0,\min\{g,1\}\}$ satisfies
$|f_z-\tilde g|\le|f_z-g|$ and $|D\tilde g|(\mathbb{R})\le|Dg|(\mathbb{R})$.
By the coarea and layer-cake formulas (cf.\ Chan and
Esedo\u{g}lu~\cite[Proposition~5.1]{CE05} and Ponce and
Spector~\cite[Theorem~1.3]{PS17}),
\[
 \begin{aligned}
 \|f_z-g\|_{L^1(\mathbb{R})}+a|Dg|(\mathbb{R})
 &\ge\|f_z-\tilde g\|_{L^1(\mathbb{R})}+a|D\tilde g|(\mathbb{R})\\
 &=\int_0^1\Big(\|f_z-\mathbf{1}_{\{\tilde g>t\}}\|_{L^1(\mathbb{R})}
                +a|D\mathbf{1}_{\{\tilde g>t\}}|(\mathbb{R})\Big)\,\mathrm{d}t.
 \end{aligned}
\]
Almost every level set in this integral has finite measure and
perimeter in $\mathbb{R}$, and conversely the characteristic function
of any such set is admissible in \eqref{eq:K}. Hence
\begin{equation}\label{eq:set-cost}
 2K(f_z,a)=\inf_{\substack{A\subset\mathbb{R}\\ \mathbf{1}_A\in BV(\mathbb{R})}}
 \big\{\|f_z-\mathbf{1}_A\|_{L^1(\mathbb{R})}
       +a|D\mathbf{1}_A|(\mathbb{R})\big\}.
\end{equation}

\begin{lemma}\label{lem:slope}
Let $f_z\in BV(\mathbb{R})$ be the characteristic function of a
section of $E$. For every $a\ge0$,
\begin{equation}\label{eq:translation}
 \tfrac14\|f_z(\cdot+2a)-f_z\|_{L^1(\mathbb{R})}\le K(f_z,a),
\end{equation}
and
\begin{equation}\label{eq:K-length}
 \min\big\{a,\tfrac12\|f_z\|_{L^1(\mathbb{R})}\big\}
 \le K(f_z,a)\le\tfrac12\|f_z\|_{L^1(\mathbb{R})}.
\end{equation}
The right derivative $\partial_a^+K(f_z,a)$ exists for every
$a\ge0$, with
\begin{equation}\label{eq:slopes}
 \partial_a^+K(f_z,0)=\tfrac12|Df_z|(\mathbb{R}),
\end{equation}
and
\begin{equation}\label{eq:slope-mass}
 \int_0^\infty\partial_a^+K(f_z,a)\,\mathrm{d}a=\tfrac12\|f_z\|_{L^1(\mathbb{R})}.
\end{equation}
\end{lemma}

\begin{proof}
By \eqref{eq:translation-competitor} and \eqref{eq:K}, we have
\eqref{eq:translation}. Every admissible set $A$ in
\eqref{eq:set-cost} has finite measure; if $|A|>0$, then
$|D\mathbf{1}_A|(\mathbb{R})\ge2$ by \cite[Proposition~3.52]{AFP00},
so
\[
 \|f_z-\mathbf{1}_A\|_{L^1(\mathbb{R})}+a|D\mathbf{1}_A|(\mathbb{R})
 \ge
 \begin{cases}
  \|f_z\|_{L^1(\mathbb{R})},& |A|=0,\\
  2a,& |A|>0.
 \end{cases}
\]
By \eqref{eq:set-cost} (and taking $A=\varnothing$ for the upper
bound), we obtain \eqref{eq:K-length}.

By concavity and \eqref{eq:K-secants}, $\partial_a^+K(f_z,a)$ exists
for every $a\ge0$. At $a=0$, by \eqref{eq:translation},
\eqref{eq:K-basic} and \eqref{eq:translation-limit} we have
\[
 \tfrac12|Df_z|(\mathbb{R})
 =\lim_{a\downarrow0}\frac{\|f_z(\cdot+2a)-f_z\|_{L^1(\mathbb{R})}}{4a}
 \le\lim_{a\downarrow0}\frac{K(f_z,a)}{a}
 =\partial_a^+K(f_z,0)
 \le\tfrac12|Df_z|(\mathbb{R}),
\]
which gives \eqref{eq:slopes}. By \eqref{eq:K-secants}, $K(f_z,\cdot)$
is Lipschitz on $[0,\infty)$ with $K(f_z,0)=0$, so by
\eqref{eq:K-length},
\begin{equation}\label{eq:K-integral}
 K(f_z,a)
 =\int_0^a\partial_b^+K(f_z,b)\,\mathrm{d}b
 \xrightarrow{\ a\to\infty\ }
 \frac12\|f_z\|_{L^1(\mathbb{R})}.
\end{equation}
This gives \eqref{eq:slope-mass}.
\end{proof}

\subsection{Rearrangement of the chord lengths and the radius function}

Fix $u\in\mathbb{S}^{n-1}$. Suppose first that $E$ is the interior of
a convex body, and extend $b_u$ in \eqref{eq:chord-length} by zero on
$u^\perp\setminus\Omega_u$. The moment in \eqref{eq:chord-moment}
depends only on the measures of the superlevel sets of $b_u$. In the
Schwarz rearrangement, each set $\{z\in\Omega_u:b_u(z)>a\}$ is
replaced by the open ball in $u^\perp$ centered at the origin with
the same measure. Denote its radius by $R_u(a)$, with $R_u(a)=0$ if
the measure is zero. By \eqref{eq:truncated-chord} and
\eqref{eq:K-interval}, for $a\ge0$,
\begin{equation}\label{eq:chord-radius}
 \begin{aligned}
 \omega_{n-1}R_u(a)^{n-1}
 &=|\{z\in\Omega_u:b_u(z)>a\}|\\
 &=\int_{u^\perp}\mathbf{1}_{\{b_u(z)>a\}}\,\mathrm{d}z
  =\int_{u^\perp}\partial_a^+K(f_z,a)\,\mathrm{d}z.
 \end{aligned}
\end{equation}
In particular, $\omega_{n-1}R_u(0)^{n-1}=|\Omega_u|$. For $E=B$ and
$a\ge0$, we have
\[
 \{z\in D:b_u(z)>a\}=\{z\in u^\perp:|z|^2+a^2<1\},
\]
and hence
\begin{equation}\label{eq:ball-radius}
 R_u(a)=\sqrt{(1-a^2)_+},\qquad a\ge0.
\end{equation}

For a general set $E$, $\partial_a^+K(f_z,a)$ can exceed $1$. For
instance, by \eqref{eq:two-intervals}, \eqref{eq:translation} and
\eqref{eq:K-basic},
\begin{equation}\label{eq:two-intervals-K}
 K(\mathbf{1}_I,a)=\min\{2a,1\},\qquad I=(0,1)\cup(2,3),
\end{equation}
since the upper and lower bounds agree on $[0,1/2]$ and $K$ is
nondecreasing and bounded by $|I|/2=1$.

As a limit of measurable difference quotients,
$(z,a)\mapsto\partial_a^+K(f_z,a)$ is measurable. By
\eqref{eq:K-secants} and \eqref{eq:bv-slices},
\[
 0\le\int_{u^\perp}\partial_a^+K(f_z,a)\,\mathrm{d}z
 \le\tfrac12\int_{u^\perp}|Df_z|(\mathbb{R})\,\mathrm{d}z
 \le\tfrac12 P(E)<\infty.
\]
We therefore extend \eqref{eq:chord-radius} to general sets by
defining
\begin{equation}\label{eq:radius}
 R_u(a):=\left(\frac{1}{\omega_{n-1}}
       \int_{u^\perp}\partial_a^+K(f_z,a)\,\mathrm{d}z
       \right)^{1/(n-1)},\qquad a\ge0.
\end{equation}
For fixed $u$, we write $R(a)=R_u(a)$. By concavity of $K(f_z,\cdot)$,
$R$ is nonincreasing. By \eqref{eq:slopes} and \eqref{eq:bv-slices},
\begin{equation}\label{eq:limits}
 \omega_{n-1} R(0)^{n-1}
 =\tfrac12\int_{u^\perp}|Df_z|(\mathbb{R})\,\mathrm{d}z
 =\tfrac12\int_{\mathbb{R}^n}|\nu_u|\,\mathrm{d}|Df|.
\end{equation}
By Tonelli's theorem, \eqref{eq:radius}, \eqref{eq:slope-mass} and
\eqref{eq:line-volume},
\begin{equation}\label{eq:radius-volume}
 \begin{aligned}
 \int_0^\infty\omega_{n-1} R(b)^{n-1}\,\mathrm{d}b
 &=\int_{u^\perp}\int_0^\infty\partial_b^+K(f_z,b)\,\mathrm{d}b\,\mathrm{d}z\\
 &=\tfrac12\int_{u^\perp}\|f_z\|_{L^1(\mathbb{R})}\,\mathrm{d}z
  =\tfrac12|E|.
 \end{aligned}
\end{equation}
Thus $0<R(0)<\infty$ and $\lim_{a\to\infty}R(a)=0$.

By \eqref{eq:K-secants}, the difference quotients of $K(f_z,\cdot)$
are bounded by $\tfrac12|Df_z|(\mathbb{R})$, which is integrable
in $z$ by \eqref{eq:bv-slices}.  For $a\ge0$, by dominated convergence,
\eqref{eq:radius} and \eqref{eq:K-integral} we have
\begin{equation}\label{eq:right-slope}
 \begin{aligned}
 \omega_{n-1} R(a+)^{n-1}
 &=\lim_{d\downarrow0}\frac1d\int_a^{a+d}\omega_{n-1} R(b)^{n-1}\,\mathrm{d}b\\
 &=\lim_{d\downarrow0}\int_{u^\perp}\frac{K(f_z,a+d)-K(f_z,a)}{d}\,\mathrm{d}z\\
 &=\int_{u^\perp}\partial_a^+K(f_z,a)\,\mathrm{d}z
  =\omega_{n-1} R(a)^{n-1}.
 \end{aligned}
\end{equation}
Similarly, for $a>0$, averaging over $(a-d,a)$ with $0<d<a$ gives
\begin{equation}\label{eq:left-slope}
 \begin{aligned}
 \omega_{n-1} R(a-)^{n-1}
 &=\lim_{d\downarrow0}\frac1d\int_{a-d}^a\omega_{n-1} R(b)^{n-1}\,\mathrm{d}b\\
 &=\lim_{d\downarrow0}\int_{u^\perp}\frac{K(f_z,a)-K(f_z,a-d)}{d}\,\mathrm{d}z\\
 &=\int_{u^\perp}\partial_a^-K(f_z,a)\,\mathrm{d}z.
 \end{aligned}
\end{equation}

Rescaling the nested balls of radii $R(a)$ by $1/R(0)$ turns the
largest one into the unit ball $D\subset u^\perp$. We define the
corresponding height function by
\begin{equation}\label{eq:inverse}
 h(r):=\frac{1}{R(0)}\sup\{a\ge0:R(a)>rR(0)\},\qquad 0<r<1,
\end{equation}
and write $h(x)=h(|x|)$ on $D\setminus\{0\}$ (with an arbitrary value
at $0$). Since $R$ is nonincreasing, right-continuous by
\eqref{eq:right-slope} and tends to zero at infinity, we have
$0<h(r)<\infty$ for $0<r<1$. Right continuity ensures that
$R(a)>rR(0)$ implies $R(b)>rR(0)$ for some $b>a$, so
\begin{equation}\label{eq:inverse-id}
 R(0)h(r)>a\quad\Longleftrightarrow\quad R(a)>rR(0)
 \qquad(a\ge0,\ 0<r<1).
\end{equation}
At $a=R(0)h(r)$, \eqref{eq:inverse-id} gives $R(b)>rR(0)$ for
$0\le b<a$ and $R(a)\le rR(0)$. Letting $b\uparrow a$, we obtain
\begin{equation}\label{eq:inverse-jump}
 R(a-)\ge rR(0)\ge R(a).
\end{equation}
The left limit in \eqref{eq:inverse-jump} is essential. For the
cylinder $E=\{z+\ell u:z\in D,\ |\ell|<a\}$ with $a>0$, by
\eqref{eq:K-interval} and \eqref{eq:radius} we have
\[
 K(f_z,b)=\mathbf{1}_D(z)\min\{a,b\},\qquad
 R(b)=\mathbf{1}_{[0,a)}(b)\qquad(b\ge0),
\]
so $R(0)h(r)=a$ and $R(a-)=1>rR(0)>0=R(a)$ for every $0<r<1$.

By \eqref{eq:inverse-id}, for every $a\ge0$,
\begin{equation}\label{eq:rescaled-levels}
 R(0)^{n-1}|\{x\in D:R(0)h(x)>a\}|
 =\omega_{n-1}R(a)^{n-1}.
\end{equation}
Integrating \eqref{eq:K-integral} over $u^\perp$, by \eqref{eq:radius}
and \eqref{eq:rescaled-levels} we obtain
\begin{equation}\label{eq:profile-integral}
 \begin{aligned}
 \int_{u^\perp}K(f_z,a)\,\mathrm{d}z
 &=\int_0^a\omega_{n-1} R(b)^{n-1}\,\mathrm{d}b\\
 &=R(0)^{n-1}\int_0^a|\{x\in D:R(0)h(x)>b\}|\,\mathrm{d}b\\
 &=R(0)^{n-1}\int_D\min\{a,R(0)h(x)\}\,\mathrm{d}x.
 \end{aligned}
\end{equation}
Letting $a\to\infty$ in \eqref{eq:profile-integral}, by
\eqref{eq:radius-volume} and monotone convergence we have
\begin{equation}\label{eq:profile-volume}
 |E|=2\int_0^\infty\omega_{n-1} R(b)^{n-1}\,\mathrm{d}b
    =2R(0)^n\int_D h(x)\,\mathrm{d}x.
\end{equation}
By \eqref{eq:line-loss}, \eqref{eq:translation} with $a=r/2$,
\eqref{eq:profile-integral} and \eqref{eq:oneinterval}, we obtain
\begin{equation}\label{eq:profile-mellin}
 \begin{aligned}
 \int_0^\infty A_E(ru)\frac{\,\mathrm{d}r}{r^{1+s}}
 &=\int_0^\infty\frac12\int_{u^\perp}\|f_z(\cdot+r)-f_z\|_{L^1(\mathbb{R})}\,\mathrm{d}z
   \frac{\,\mathrm{d}r}{r^{1+s}}\\
 &\le2\int_0^\infty\int_{u^\perp}K(f_z,r/2)\,\mathrm{d}z\frac{\,\mathrm{d}r}{r^{1+s}}\\
 &=R(0)^{n-1}\int_D\int_0^\infty
       \min\{r,2R(0)h(x)\}\frac{\,\mathrm{d}r}{r^{1+s}}\,\mathrm{d}x\\
 &=\frac{2^{1-s}}{s(1-s)}R(0)^{n-s}\int_D h^{1-s}\,\mathrm{d}x,
 \end{aligned}
\end{equation}
which is finite by \eqref{eq:profile-volume} and $h^{1-s}\le1+h$.
Equality holds for every convex body by \eqref{eq:K-interval}.

For $E=B$, \eqref{eq:ball-radius} and \eqref{eq:inverse-id} give
$R(0)=1$ and $|x|^2+h(x)^2=1$ for $x\in D\setminus\{0\}$. By
\eqref{eq:line-volume},
\begin{equation}\label{eq:hemisphere}
 2\int_D\sqrt{1-|z|^2}\,\mathrm{d}z=\omega_n.
\end{equation}
Using $P(B)=|\mathbb{S}^{n-1}|$ and
$(n-1)\omega_{n-1}=2\pi^{(n-1)/2}/\Gamma\big(\frac{n-1}{2}\big)$ in
\eqref{eq:slicing-radial} and \eqref{eq:chord-moment}, we obtain
(cf.\ Garofalo~\cite[Proposition~1.1]{Gar20})
\begin{equation}\label{eq:ball}
 \begin{aligned}
 \frac{s(1-s)}{2^{1-s}}\frac{P_s(B)}{P(B)}
 &=\int_D(1-|z|^2)^{(1-s)/2}\,\mathrm{d}z\\
 &=(n-1)\omega_{n-1}\int_0^1(1-r^2)^{(1-s)/2}r^{n-2}\,\mathrm{d}r\\
 &=\frac{(n-1)\omega_{n-1}}{2}\int_0^1(1-t)^{(1-s)/2}t^{(n-3)/2}\,\mathrm{d}t\\
 &=\frac{\pi^{(n-1)/2}\Gamma\big(\frac{3-s}{2}\big)}
        {\Gamma\big(\frac{n+2-s}{2}\big)}.
 \end{aligned}
\end{equation}

\section{A perimeter estimate for parallel sections}\label{sec:direction}
Fix $u\in\mathbb{S}^{n-1}$ and write $f=\mathbf{1}_E$. Before
treating general sets, we explain the estimate when $E$ is the
interior of a convex body. In this case, $b_+$ is concave and $b_-$
is convex on $\Omega_u$, so both are locally Lipschitz. Fix $a>0$,
$0<r<1$ and $t=\sqrt{1-r^2}$. Since $\nabla b_u=0$ a.e.\ on
$\{z\in\Omega_u:b_u(z)=a\}$, by \eqref{eq:chord-length} and the
convexity and evenness of $\xi\mapsto\max\{t|\xi|,r\}$ we have, for
a.e.\ $z\in\Omega_u$,
\begin{equation}\label{eq:chord-variation}
 \begin{aligned}
 t|\nabla_z\min\{a,b_u(z)\}|
   +r\partial_a^-\min\{a,b_u(z)\}
 &=
 \begin{cases}
  t|\nabla b_u(z)|, & b_u(z)<a,\\
  r, & b_u(z)\ge a
 \end{cases}\\
 &\le\max\{t|\nabla b_u(z)|,r\}\\
 &=\max\left\{
   \frac{t}{2}|\nabla b_+(z)-\nabla b_-(z)|,r
   \right\}\\
 &\le\frac12\big(
   \max\{t|\nabla b_+(z)|,r\}
   +\max\{t|\nabla b_-(z)|,r\}\big).
 \end{aligned}
\end{equation}
At a.e.\ point of the graphs $z+b_\pm(z)u$, the exterior unit normal
to $E$ is
\[
 \nu(z+b_\pm(z)u)
 =\pm\frac{u-\nabla b_\pm(z)}{\sqrt{1+|\nabla b_\pm(z)|^2}},
\]
and hence
\[
 \max\{t|\nu_\perp|,r|\nu_u|\}\sqrt{1+|\nabla b_\pm(z)|^2}
 =\max\{t|\nabla b_\pm(z)|,r\}.
\]
For $E=B$, the terms $t|\nabla b_u(z)|$ and $r$ agree at $|z|=r$,
where $b_u(z)=t$. Taking $a=t$ gives, for a.e.\ $z\in D$,
\begin{equation}\label{eq:ball-split}
 \begin{aligned}
 \left.\big(t|\nabla_z\min\{a,b_u(z)\}|
              +r\partial_a^-\min\{a,b_u(z)\}\big)\right|_{a=t}
 &=r\mathbf{1}_{\{|z|<r\}}
       +\frac{t|z|}{\sqrt{1-|z|^2}}\mathbf{1}_{\{r<|z|<1\}}\\
 &=\max\left\{\frac{t|z|}{\sqrt{1-|z|^2}},r\right\},
 \end{aligned}
\end{equation}
so both inequalities in \eqref{eq:chord-variation} are equalities for
$E=B$ and $a=t$.

The graphs of $b_\pm$ over $\Omega_u$ may miss part of $\partial E$:
for a cylinder with axis $u$, $b_u$ is constant on its projection,
while its extension by zero jumps at the boundary of $\Omega_u$. For
general sets $E$, we therefore replace $\min\{a,b_u(z)\}$ by
$K(f_z,a)$ and estimate the total variation
$|D_z K(f_\cdot,a)|(u^\perp)$ on all of $u^\perp$ together with the
left derivative $\partial_a^-K(f_z,a)$.

\subsection{The dual formula and the change of scale}

In \eqref{eq:chord-variation}, only chords shorter than $2a$
contribute to the transverse gradient, while the left derivative in
$a$ counts the chords of length at least $2a$. For general sections,
a single maximizer in the dual formula for $K$ yields a similar
separation on each line. The two constraints in \eqref{eq:dual-K}
reflect the two terms in \eqref{eq:K}: $|\phi'|\le1$ controls the
pairing of $F-g$ with $\phi'$, while $|\phi|\le a$ controls the
pairing of $\phi$ with $Dg$ after integration by parts (see
Dabrock~\cite[Theorem~3.7]{Dab17} for a related dual description of
minimizers of the $TV$--$L^1$ functional). We prove \eqref{eq:dual-K}
directly on $\mathbb{R}$ and bound the difference quotient in $a$ by
the variation of $F$ on $\{|\phi|=b\}$.

\begin{lemma}\label{lem:dual}
For every $F\in L^1(\mathbb{R})$ and $a\ge0$,
\begin{equation}\label{eq:dual-K}
 2K(F,a)=
 \max_{\substack{\|\phi\|_{L^\infty(\mathbb{R})}\le a\\ \operatorname{Lip}_{\mathbb{R}}(\phi)\le1}}
 \int_{\mathbb{R}} F\phi'\,\mathrm{d}\ell.
\end{equation}
The maximum is taken over Lipschitz functions $\phi\colon\mathbb{R}\to\mathbb{R}$.
If $F\in BV(\mathbb{R})$, $0<b<a$ and $\phi$ is a maximizer
in \eqref{eq:dual-K} at scale $b$, then
\begin{equation}\label{eq:clipping}
 2\,\frac{K(F,a)-K(F,b)}{a-b}
 \le |DF|\big(\{\ell\in\mathbb{R}:|\phi(\ell)|=b\}\big).
\end{equation}
\end{lemma}

\begin{proof}
Let $g\in BV(\mathbb{R})$ and let $\phi$ be a bounded Lipschitz
function on $\mathbb{R}$. Since $g\phi\in BV(\mathbb{R})$, we have
$D(g\phi)(\mathbb{R})=0$, and the product rule gives
\begin{equation}\label{eq:line-ibp}
 \int_{\mathbb{R}}g\phi'\,\mathrm{d}\ell
 =-\int_{\mathbb{R}}\phi\,\mathrm{d}Dg.
\end{equation}
Thus every admissible $\phi$ in \eqref{eq:dual-K} satisfies
\[
 \int_{\mathbb{R}}F\phi'\,\mathrm{d}\ell
 =\int_{\mathbb{R}}(F-g)\phi'\,\mathrm{d}\ell
  -\int_{\mathbb{R}}\phi\,\mathrm{d}Dg
 \le\|F-g\|_{L^1(\mathbb{R})}+a|Dg|(\mathbb{R}).
\]
Taking the infimum over $g$ gives the upper bound $2K(F,a)$.

For the reverse inequality, \eqref{eq:K} shows that
$G\mapsto 2K(G,a)$ is a seminorm on $L^1(\mathbb{R})$ bounded by
$\|G\|_{L^1(\mathbb{R})}$. By the Hahn--Banach theorem and
$L^1$--$L^\infty$ duality, there exists $\psi\in L^\infty(\mathbb{R})$
with $\|\psi\|_{L^\infty(\mathbb{R})}\le1$ such that
\[
 \int_{\mathbb{R}}F\psi\,\mathrm{d}\ell=2K(F,a),\qquad
 \left|\int_{\mathbb{R}}G\psi\,\mathrm{d}\ell\right|\le2K(G,a)
 \quad\text{for all }G\in L^1(\mathbb{R}).
\]
The primitive $\Psi(\ell)=\int_0^\ell\psi(t)\,\mathrm{d}t$ is
$1$-Lipschitz, and for $x<y$,
\[
 |\Psi(y)-\Psi(x)|
 \le 2K(\mathbf{1}_{(x,y)},a)
 \le a|D\mathbf{1}_{(x,y)}|(\mathbb{R})=2a.
\]
Hence $\sup_{\mathbb{R}}\Psi-\inf_{\mathbb{R}}\Psi\le2a$, so
$\phi=\Psi-\tfrac12\big(\sup_{\mathbb{R}}\Psi+\inf_{\mathbb{R}}\Psi\big)$
is admissible in \eqref{eq:dual-K} with $\phi'=\psi$ a.e.\ and
attains $2K(F,a)$.

Now let $\phi$ be a maximizer at scale $b$. For $0<d<b$, the
truncation $\phi_{b-d}=\max\{-(b-d),\min\{\phi,b-d\}\}$ is admissible
at scale $b-d$ and satisfies
\[
 |\phi-\phi_{b-d}|=(|\phi|-b+d)_+
 \le d\,\mathbf{1}_{\{|\phi|>b-d\}}.
\]
By concavity of $K(F,\cdot)$, \eqref{eq:dual-K} and \eqref{eq:line-ibp},
\[
 \begin{aligned}
 2\,\frac{K(F,a)-K(F,b)}{a-b}
 &\le 2\,\frac{K(F,b)-K(F,b-d)}{d}\\
 &\le -\frac1d\int_{\mathbb{R}}(\phi-\phi_{b-d})\,\mathrm{d}DF\\
 &\le |DF|\big(\{\ell\in\mathbb{R}:|\phi(\ell)|>b-d\}\big).
 \end{aligned}
\]
Since $|\phi|\le b$ and $|DF|(\mathbb{R})<\infty$, letting
$d\downarrow0$ gives \eqref{eq:clipping}.
\end{proof}

\subsection{Variation of parallel sections}

We write $D_z$ for the distributional derivative on $u^\perp$.
Chleb\'ik, Cianchi and Fusco~\cite[Lemma~3.1]{CCF05} expressed
the distributional gradient of the section length
$z\mapsto\|f_z\|_{L^1(\mathbb{R})}$ in terms of the transverse
component of $Df$. By \eqref{eq:K-integral}, the section length is
the limit of $2K(f_z,a)$ as $a\to\infty$, whereas at finite scales
the length alone does not determine $K$: for example, $(0,2)$ and
$(0,1)\cup(2,3)$ both have length $2$, yet for $0<a<1/2$,
\eqref{eq:K-interval} and \eqref{eq:two-intervals-K} give
\[
 K(\mathbf{1}_{(0,2)},a)=a,\qquad
 K(\mathbf{1}_{(0,1)\cup(2,3)},a)=2a.
\]
We estimate the variation in $z$ and the left derivative in $a$
together. The left derivative is needed because at $a=R(0)h(r)$ the
bound $R(a-)\ge rR(0)$ in \eqref{eq:inverse-jump} holds even when $R$
has a jump.
\begin{proposition}\label{prop:variation}
Let $a>0$. Then $K(f_\cdot,a)\in BV(u^\perp)$, and for every $0\le r\le1$ with
$t=\sqrt{1-r^2}$,
\begin{equation}\label{eq:variation}
 t|D_z K(f_\cdot,a)|(u^\perp)+r\omega_{n-1} R(a-)^{n-1}
 \le\frac12\int_{\mathbb{R}^n}\max\{t|\nu_\perp|,r|\nu_u|\}\,\mathrm{d}|Df|.
\end{equation}
\end{proposition}

\begin{proof}
Fix $0<b<a$ and consider first $g\in C_c^\infty(\mathbb{R}^n)$. Write
$g_z(\ell)=g(z+\ell u)$ and denote by $\nabla_z$ and $\partial_u$ the
derivatives in $u^\perp$ and along $u$, respectively. Since
$z\mapsto g_z$ belongs to $C_c^1(u^\perp;L^1(\mathbb{R}))$, by
\eqref{eq:K-lipschitz} and $K(0,b)=0$, $K(g_\cdot,b)$ is Lipschitz
with compact support on $u^\perp$.

At a point $z$ where $K(g_\cdot,b)$ is differentiable,
Lemma~\ref{lem:dual} gives a maximizer $\phi$ in \eqref{eq:dual-K}
for $g_z$ at scale $b$. For this fixed $\phi$,
\[
 2K(g_y,b)\ge\int_{\mathbb{R}}g_y(\ell)\phi'(\ell)\,\mathrm{d}\ell
 \qquad(y\in u^\perp),
\]
with equality at $y=z$, so their gradients agree at $z$. Since
$\phi'=0$ a.e.\ on $\{|\phi|=b\}$, we have
\begin{equation}\label{eq:transverse-test}
 2|\nabla_z K(g_\cdot,b)(z)|
 =\left|\int_{\mathbb{R}}\nabla_z g(z+\ell u)\phi'(\ell)\,\mathrm{d}\ell\right|
 \le\int_{\{|\phi|<b\}}|\nabla_z g(z+\ell u)|\,\mathrm{d}\ell.
\end{equation}
For the same $\phi$, by \eqref{eq:clipping},
\begin{equation}\label{eq:scale-test}
 2\,\frac{K(g_z,a)-K(g_z,b)}{a-b}
 \le\int_{\{|\phi|=b\}}|\partial_u g(z+\ell u)|\,\mathrm{d}\ell.
\end{equation}
Since $\{|\phi|<b\}$ and $\{|\phi|=b\}$ are disjoint, by
\eqref{eq:transverse-test} and \eqref{eq:scale-test} we obtain, for
a.e.\ $z\in u^\perp$,
\begin{equation}\label{eq:variation-line}
 \begin{aligned}
 2t|\nabla_z K(g_\cdot,b)(z)|&+2r\,\frac{K(g_z,a)-K(g_z,b)}{a-b}\\
 &\le\int_{\mathbb{R}}
 \max\{t|\nabla_z g(z+\ell u)|,r|\partial_u g(z+\ell u)|\}\,\mathrm{d}\ell.
 \end{aligned}
\end{equation}

Integrate \eqref{eq:variation-line} over $u^\perp$ and let $g\to f$
strictly in $BV(\mathbb{R}^n)$ by smooth approximation
\cite[Theorem~3.9]{AFP00} and a cutoff at infinity. By
\eqref{eq:K-lipschitz}, $K(g_\cdot,b)\to K(f_\cdot,b)$ and
$K(g_\cdot,a)\to K(f_\cdot,a)$ in $L^1(u^\perp)$. Since
$\nu\mapsto\max\{t|\nu_\perp|,r|\nu_u|\}$ is continuous and even on
$\mathbb{S}^{n-1}$, Reshetnyak's continuity theorem
\cite[Theorem~2.39]{AFP00} gives convergence of the perimeter
integral. By lower semicontinuity of total variation, taking $r=0$
gives $K(f_\cdot,b)\in BV(u^\perp)$, and for $0\le r\le1$ we have
\begin{equation}\label{eq:variation-secant}
 t|D_z K(f_\cdot,b)|(u^\perp)
   +r\int_{u^\perp}\frac{K(f_z,a)-K(f_z,b)}{a-b}\,\mathrm{d}z
 \le\frac12\int_{\mathbb{R}^n}
       \max\{t|\nu_\perp|,r|\nu_u|\}\,\mathrm{d}|Df|.
\end{equation}
As $b\uparrow a$, by \eqref{eq:K-secants} and \eqref{eq:bv-slices} we
have $K(f_\cdot,b)\to K(f_\cdot,a)$ in $L^1(u^\perp)$. Letting
$b\uparrow a$ in \eqref{eq:variation-secant}, by lower semicontinuity
and \eqref{eq:left-slope} we obtain \eqref{eq:variation}.
\end{proof}

\subsection{A lower bound by the coarea formula}

To obtain a lower bound for $|D_z K(f_\cdot,a)|(u^\perp)$
in terms of $R$, we apply the isoperimetric inequality in
$u^\perp$ to the superlevel sets of $K(f_\cdot,a)$.
For every measurable set $A\subset u^\perp$ of finite
$(n-1)$-dimensional measure, we have
\begin{equation}\label{eq:meridian-iso}
 |D_z\mathbf{1}_A|(u^\perp)
 \ge (n-1)\omega_{n-1}^{1/(n-1)}|A|^{(n-2)/(n-1)}.
\end{equation}
For $n\ge3$, \eqref{eq:meridian-iso} follows from
\eqref{eq:iso} in dimension $n-1$. For $n=2$, we adopt
the convention $x^0=\mathbf{1}_{\{x>0\}}$ for $x\ge0$.
Since $\omega_1=2$, \eqref{eq:meridian-iso} reduces to
\(|D_z\mathbf{1}_A|(u^\perp)\ge2\mathbf{1}_{\{|A|>0\}}\),
which is an immediate consequence of
\cite[Proposition~3.52]{AFP00}.

\begin{lemma}\label{lem:lower}
For every $a>0$,
\begin{equation}\label{eq:lower}
 |D_z K(f_\cdot,a)|(u^\perp)
 \ge (n-1)\omega_{n-1}\int_0^a R(b)^{n-2}\,\mathrm{d}b.
\end{equation}
\end{lemma}

\begin{proof}
Fix $a>0$ and set
\[
 d(v):=|\{z\in u^\perp:K(f_z,a)>v\}|,\qquad v>0.
\]
By Proposition~\ref{prop:variation}, $K(f_\cdot,a)\in BV(u^\perp)$,
so $d(v)<\infty$ for every $v>0$. By the coarea formula
\cite[Theorem~3.40]{AFP00} and \eqref{eq:meridian-iso},
\begin{equation}\label{eq:section-coarea}
 \begin{aligned}
 |D_z K(f_\cdot,a)|(u^\perp)
 &=\int_0^\infty
   \big|D_z\mathbf{1}_{\{z\in u^\perp:K(f_z,a)>v\}}\big|(u^\perp)\,\mathrm{d}v\\
 &\ge (n-1)\omega_{n-1}^{1/(n-1)}
       \int_0^\infty d(v)^{(n-2)/(n-1)}\,\mathrm{d}v.
 \end{aligned}
\end{equation}
If a.e.\ section of positive length is an interval up to null sets,
then by \eqref{eq:K-interval} and \eqref{eq:radius} we have
$d(v)=\omega_{n-1}R(v)^{n-1}$ for $0<v<a$ and $d(v)=0$ for $v\ge a$.
For disconnected sections, however, even the pointwise bound
$d(v)\ge\omega_{n-1}R(v)^{n-1}$ on $(0,a)$ can fail: for
$E=\{z+\ell u:z\in D,\ \ell\in(0,1)\cup(2,3)\}$ and $0<a<1/2$,
\eqref{eq:two-intervals-K} gives
\[
 d(v)=\omega_{n-1}\mathbf{1}_{(0,2a)}(v)\quad(v>0),\qquad
 \omega_{n-1}R(v)^{n-1}=2\omega_{n-1}\quad(0<v<a).
\]

We therefore compare integrals over $(0,b)$. For every $b>0$, by
\eqref{eq:K-length} we have
\[
 \min\{b,K(f_z,a)\}
 \le\min\big\{b,\tfrac12\|f_z\|_{L^1(\mathbb{R})}\big\}
 \le K(f_z,b).
\]
Since the left-hand side is also bounded by $K(f_z,a)$, by
monotonicity in $a$, the layer-cake formula and
\eqref{eq:profile-integral} we obtain
\begin{equation}\label{eq:cut}
 \begin{aligned}
 \int_0^b d(v)\,\mathrm{d}v
 &=\int_{u^\perp}\min\{b,K(f_z,a)\}\,\mathrm{d}z\\
 &\le\int_{u^\perp}K(f_z,\min\{a,b\})\,\mathrm{d}z
  =\int_0^{\min\{a,b\}}\omega_{n-1}R(v)^{n-1}\,\mathrm{d}v.
 \end{aligned}
\end{equation}
Letting $b\to\infty$ in the first equality of \eqref{eq:cut}, by
\eqref{eq:profile-integral} and \eqref{eq:radius-volume} we have
\begin{equation}\label{eq:equal-mass}
 \int_0^\infty d(v)\,\mathrm{d}v
 =\int_{u^\perp}K(f_z,a)\,\mathrm{d}z
 =\int_0^a\omega_{n-1}R(v)^{n-1}\,\mathrm{d}v<\infty.
\end{equation}

By \eqref{eq:cut} and \eqref{eq:equal-mass}, the function
$v\mapsto\omega_{n-1}R(v)^{n-1}\mathbf{1}_{(0,a)}(v)$ majorizes $d$
on $(0,\infty)$ (cf.\ \cite[Theorem~2.1]{Cho74}). For $\lambda>0$,
by monotonicity of $d$ and $R$ and \eqref{eq:cut},
\[
 \begin{aligned}
 \int_0^\infty(d(v)-\lambda)_+\,\mathrm{d}v
 &=\sup_{b\ge0}\left\{\int_0^b d(v)\,\mathrm{d}v-\lambda b\right\}\\
 &\le\sup_{b\ge0}\left\{\int_0^{\min\{a,b\}}\omega_{n-1}R(v)^{n-1}
                           \,\mathrm{d}v-\lambda b\right\}\\
 &=\int_0^a\big(\omega_{n-1}R(v)^{n-1}-\lambda\big)_+\,\mathrm{d}v.
 \end{aligned}
\]
Subtracting both sides from \eqref{eq:equal-mass} gives
\begin{equation}\label{eq:truncated-mass}
 \int_0^\infty\min\{\lambda,d(v)\}\,\mathrm{d}v
 \ge\int_0^a\min\{\lambda,\omega_{n-1}R(v)^{n-1}\}\,\mathrm{d}v.
\end{equation}
For $n\ge3$ and $x>0$,
\[
 \begin{aligned}
 \int_0^\infty\min\{\lambda,x\}\frac{\mathrm{d}\lambda}{\lambda^{n/(n-1)}}
 &=\int_0^x\lambda^{-1/(n-1)}\,\mathrm{d}\lambda
   +x\int_x^\infty\lambda^{-n/(n-1)}\,\mathrm{d}\lambda\\
 &=\frac{(n-1)^2}{n-2}x^{(n-2)/(n-1)},
 \end{aligned}
\]
which also holds at $x=0$. Integrating \eqref{eq:truncated-mass}
against $\lambda^{-n/(n-1)}\,\mathrm{d}\lambda$, by Tonelli's theorem
we obtain
\begin{equation}\label{eq:meridian-distribution}
 \int_0^\infty d(v)^{(n-2)/(n-1)}\,\mathrm{d}v
 \ge\omega_{n-1}^{(n-2)/(n-1)}\int_0^a R(v)^{n-2}\,\mathrm{d}v.
\end{equation}
For $n=2$, \eqref{eq:meridian-distribution} follows by dividing
\eqref{eq:truncated-mass} by $\lambda$ and applying monotone
convergence as $\lambda\downarrow0$. By \eqref{eq:section-coarea} and
\eqref{eq:meridian-distribution}, we obtain \eqref{eq:lower}.
\end{proof}

We now choose $a$ in \eqref{eq:variation}. Fix $0<r<1$ and
$t=\sqrt{1-r^2}$. For the ball, the two terms in \eqref{eq:ball-split}
agree at $|z|=r$, where the chord half-length is $t$. For a general
set, we take the height at the same relative radius, namely
$a=R(0)h(r)$. By \eqref{eq:inverse-jump}, \eqref{eq:variation} and
Lemma~\ref{lem:lower}, we have
\begin{equation}\label{eq:meridian}
 \begin{aligned}
 \frac12\int_{\mathbb{R}^n}\max\{t|\nu_\perp|,r|\nu_u|\}\,\mathrm{d}|Df|
 &\ge t|D_z K(f_\cdot,a)|(u^\perp)+r\omega_{n-1} R(a-)^{n-1}\\
 &\ge (n-1)\omega_{n-1} t\int_0^{R(0)h(r)}R(b)^{n-2}\,\mathrm{d}b
     +\omega_{n-1} R(0)^{n-1} r^n.
 \end{aligned}
\end{equation}
For $E=B$, we have $R(b)=\sqrt{(1-b^2)_+}$ and $a=t$, and on the two
hemispheres over $D$ (with $v=|z|$), $|\nu_\perp|=v$,
$|\nu_u|=\sqrt{1-v^2}$ and $\mathrm{d}|D\mathbf{1}_B|=\mathrm{d}z/\sqrt{1-v^2}$.
Splitting the integral at $v=r$ and setting $b=\sqrt{1-v^2}$ gives
\[
 \begin{aligned}
 \frac12\int_{\mathbb{R}^n}\max\{t|\nu_\perp|,r|\nu_u|\}\,\mathrm{d}|D\mathbf{1}_B|
 &=(n-1)\omega_{n-1}\int_0^1\max\left\{\frac{tv}{\sqrt{1-v^2}},r\right\}v^{n-2}\,\mathrm{d}v\\
 &=\omega_{n-1} r^n+(n-1)\omega_{n-1} t\int_r^1\frac{v^{n-1}}{\sqrt{1-v^2}}\,\mathrm{d}v\\
 &=\omega_{n-1} r^n+(n-1)\omega_{n-1} t\int_0^t(1-b^2)^{(n-2)/2}\,\mathrm{d}b,
 \end{aligned}
\]
so equality holds in \eqref{eq:meridian} for $E=B$ at every
$r\in(0,1)$.
\section{The sharp moment inequality and integration over the sphere}\label{sec:hemisphere}

\subsection{The choice of the weight}

We will bound $R(0)^{n-s}\int_D h^{1-s}\,\mathrm{d}x$ in
\eqref{eq:profile-mellin} by integrating \eqref{eq:meridian} against
a weight that preserves equality for the ball. Suppose first that
$|E|=\omega_n$. By \eqref{eq:profile-volume},
\begin{equation}\label{eq:normalized-moment}
 R(0)^{n-s}\int_D h^{1-s}\,\mathrm{d}x
 =R(0)^{n-1}
  \left(\frac{2}{\omega_n}\int_D h\,\mathrm{d}x\right)^{-(1-s)/n}
  \int_D h^{1-s}\,\mathrm{d}x.
\end{equation}
The change of variable $b=R(0)y$ in \eqref{eq:meridian} produces the
same factor $R(0)^{n-1}$ in both terms on the right-hand side. After
factoring out $R(0)^{n-1}$ in \eqref{eq:normalized-moment}, we seek
an upper bound of the form $\int_D wh\,\mathrm{d}x$ plus a constant,
with equality at the upper hemisphere.

For $\psi\in C_c^\infty(D)$, the perturbation
$\sqrt{1-|x|^2}+\epsilon\psi(x)$ is nonnegative for small
$|\epsilon|$. If such an upper bound holds, its first variation at
$\epsilon=0$ must match that of the normalized moment. By
\eqref{eq:hemisphere},
\[
 \begin{aligned}
 &\left.\frac{\mathrm{d}}{\mathrm{d}\epsilon}\right|_{\epsilon=0}
 \left[
 \left(1+\frac{2\epsilon}{\omega_n}\int_D\psi\,\mathrm{d}x\right)^{-(1-s)/n}
 \int_D\big(\sqrt{1-|x|^2}+\epsilon\psi(x)\big)^{1-s}\,\mathrm{d}x
 \right]\\
 &\quad=(1-s)\int_D(1-|x|^2)^{-s/2}\psi(x)\,\mathrm{d}x-\frac{2(1-s)}{n\omega_n}
    \left(\int_D(1-|z|^2)^{(1-s)/2}\,\mathrm{d}z\right)
    \int_D\psi(x)\,\mathrm{d}x.
 \end{aligned}
\]
Equating this derivative to $\int_D w\psi\,\mathrm{d}x$ for all
$\psi\in C_c^\infty(D)$ determines $w$. We set
\begin{equation}\label{eq:weight}
 \begin{aligned}
 \gamma_{n,s}&:=\frac{2}{n\omega_n}\int_D(1-|z|^2)^{(1-s)/2}\,\mathrm{d}z
   =\frac{2^s s(1-s)P_s(B)}{P(B)^2},\\
 w(r)&:=(1-s)\big((1-r^2)^{-s/2}-\gamma_{n,s}\big),\qquad 0\le r<1,
 \end{aligned}
\end{equation}
and write $w(x)=w(|x|)$ on $D$, where the second formula for
$\gamma_{n,s}$ follows from \eqref{eq:ball}. Since
$1-r<\sqrt{1-r^2}<1$ for $0<r<1$,
\[
 \frac{\omega_n}{2}
 =\int_D\sqrt{1-|x|^2}\,\mathrm{d}x
 >(n-1)\omega_{n-1}\int_0^1(1-r)r^{n-2}\,\mathrm{d}r
 =\frac{\omega_{n-1}}{n}
 >\frac{\omega_n \gamma_{n,s}}{2},
\]
so $0<\gamma_{n,s}<1$, $0<w(r)\le(1-s)(1-r^2)^{-s/2}$, and
$w'(r)=s(1-s)r(1-r^2)^{-1-s/2}>0$ on $(0,1)$. By \eqref{eq:hemisphere}
and \eqref{eq:weight},
\[
 \int_D w(x)\sqrt{1-|x|^2}\,\mathrm{d}x
 =(1-s)\left(\frac{n\omega_n \gamma_{n,s}}{2}-\frac{\omega_n \gamma_{n,s}}{2}\right)
 =\frac{(n-1)(1-s)\omega_n \gamma_{n,s}}{2},
\]
and hence
\begin{equation}\label{eq:weight-mass}
 \int_D (1-|x|^2)^{(1-s)/2}\,\mathrm{d}x
 -\int_D w(x)\sqrt{1-|x|^2}\,\mathrm{d}x
 =\frac{(1+(n-1)s)\omega_n \gamma_{n,s}}{2}.
\end{equation}

\subsection{A sharp bound for the moment}

Let $v=(2/\omega_n)\int_D h\,\mathrm{d}x$. By the concavity of
$y\mapsto y^{1-s}$ on $[0,\infty)$, we have
\[
 y^{1-s}\le(1-s)t^{-s}y+st^{1-s},
 \qquad y\ge0,\quad t>0.
\]
Taking $y=h(x)$ and $t=\sqrt{1-|x|^2}$, integrating over $D$
and using \eqref{eq:weight}, we obtain
\[
 \begin{aligned}
 \int_D h^{1-s}\,\mathrm{d}x
 &\le (1-s)\int_D(1-|x|^2)^{-s/2}h(x)\,\mathrm{d}x
      +s\int_D(1-|x|^2)^{(1-s)/2}\,\mathrm{d}x\\
 &=\int_D wh\,\mathrm{d}x
   +\frac{\omega_n\gamma_{n,s}}{2}\big((1-s)v+ns\big).
 \end{aligned}
\]
At $v=1$, this gives the constant in \eqref{eq:weight-mass}. However,
even when $|E|=\omega_n$, the quantity $v=R(0)^{-n}$ depends on the
direction $u$. For instance, as a constant function $h$ tends to $0$,
this upper bound tends to $ns\omega_n\gamma_{n,s}/2$, whereas the
bound in \eqref{eq:height} tends to $0$. We therefore apply Young's
inequality to the normalized moment with a coefficient depending on
$v$.

\begin{lemma}\label{lem:height}
Let $h\ge0$ be measurable on $D$ with $h,wh\in L^1(D)$, and set
$v=(2/\omega_n)\int_D h\,\mathrm{d}x$. Then
\begin{equation}\label{eq:height}
 \int_D h^{1-s}\,\mathrm{d}x
 \le v^{(1-s)/n}\left(\int_D wh\,\mathrm{d}x+
                 \frac{(1+(n-1)s)\omega_n \gamma_{n,s}}{2}\right).
\end{equation}
If $v>0$, equality holds if and only if $|x|^2+h(x)^2=1$ for a.e.\ $x\in D$.
In particular, \eqref{eq:height} is strict whenever $v>0$ and $v\ne1$.
\end{lemma}

\begin{proof}
If $v=0$, both sides vanish. Let $v>0$ and set
\[
 A(x):=(1-|x|^2)^{-s/2}-\gamma_{n,s}
       +\frac{\gamma_{n,s}}{v}>0,\qquad x\in D.
\]
By \eqref{eq:weight} and the definition of $v$,
\[
 (1-s)\int_D Ah\,\mathrm{d}x
 =\int_D wh\,\mathrm{d}x+\frac{(1-s)\gamma_{n,s}}{v}\cdot\frac{v\omega_n}{2}
 =\int_D wh\,\mathrm{d}x+\frac{(1-s)\omega_n \gamma_{n,s}}{2}.
\]
For $0\le y\le1$, set
\[
 \Phi_v(y)=v^{-\frac{1-s}{ns}}(1-y+y/v)^{-\frac{1-s}{s}}.
\]
By \eqref{eq:weight} and the definition of $v$,
\[
 (1-s)\int_D Ah\,\mathrm{d}x
 =\int_D wh\,\mathrm{d}x+\frac{(1-s)\gamma_{n,s}}{v}\cdot\frac{v\omega_n}{2}
 =\int_D wh\,\mathrm{d}x+\frac{(1-s)\omega_n \gamma_{n,s}}{2}.
\]
For $0\le y\le1$, define
\[
 \Phi_v(y):=v^{-\frac{1-s}{ns}}(1-y+y/v)^{-\frac{1-s}{s}}.
\]
By Young's inequality,
\begin{equation}\label{eq:moment-young}
 \begin{aligned}
 v^{-\frac{1-s}{n}}h^{1-s}
 &=(Ah)^{1-s}\left(v^{-\frac{1-s}{ns}}A^{-\frac{1-s}{s}}\right)^s\\
 &\le(1-s)Ah+s\,v^{-\frac{1-s}{ns}}A^{-\frac{1-s}{s}}\\
 &=(1-s)Ah+s(1-|x|^2)^{(1-s)/2}
       \Phi_v\big(\gamma_{n,s}(1-|x|^2)^{s/2}\big).
 \end{aligned}
\end{equation}
Integrating \eqref{eq:moment-young} over $D$ gives
\begin{equation}\label{eq:height-reduction}
 \begin{aligned}
 v^{-\frac{1-s}{n}}\int_D h^{1-s}\,\mathrm{d}x
 &\le\int_D wh\,\mathrm{d}x+\frac{(1-s)\omega_n \gamma_{n,s}}{2}\\
 &\quad+s\int_D(1-|x|^2)^{(1-s)/2}
            \Phi_v\big(\gamma_{n,s}(1-|x|^2)^{s/2}\big)\,\mathrm{d}x.
 \end{aligned}
\end{equation}
By \eqref{eq:height-reduction}, it suffices to show that
\begin{equation}\label{eq:moment-target}
 \frac{2}{n\omega_n \gamma_{n,s}}\int_D(1-|x|^2)^{(1-s)/2}
       \Phi_v\big(\gamma_{n,s}(1-|x|^2)^{s/2}\big)\,\mathrm{d}x\le1,
\end{equation}
with strict inequality when $v\ne1$.

By \eqref{eq:weight}, the left-hand side of \eqref{eq:moment-target}
is an average of $\Phi_v$ on $[0,\gamma_{n,s}]$. Note that
\[
 \Phi_1(y)=1,\qquad
 \left.\frac{\partial}{\partial v}\Phi_v(y)\right|_{v=1}
 =\frac{1-s}{s}\left(y-\frac1n\right),
\]
so any probability measure on $[0,1]$ for which the average of
$\Phi_v$ is maximal at $v=1$ has mean $1/n$. Moreover,
\begin{equation}\label{eq:phi-convexity}
 \Phi_v''(y)
 =\frac{1-s}{s^2}\frac{(1/v-1)^2}{(1-y+y/v)^2}\Phi_v(y),
\end{equation}
so $\Phi_v$ is strictly convex for $v\ne1$. We compare its average in
\eqref{eq:moment-target} with an average that equals $1$ for every
$v>0$.

Under the substitution $t=(y/v)/(1-y+y/v)$ on $(0,1)$, we have
\[
 \frac{t}{1-t}=\frac{1}{v}\frac{y}{1-y},\qquad
 1-t=\frac{1-y}{1-y+y/v},\qquad
 \frac{\mathrm{d}t}{t(1-t)}=\frac{\mathrm{d}y}{y(1-y)}.
\]
Consider the beta density
\[
 g(y):=
 \frac{y^{\frac{1-s}{ns}-1}(1-y)^{\frac{(n-1)(1-s)}{ns}-1}}
      {\mathrm{B}\big(\frac{1-s}{ns},\frac{(n-1)(1-s)}{ns}\big)},
 \qquad 0<y<1,
\]
where $\mathrm{B}$ is Euler's beta function. Then
\[
 \begin{aligned}
 g(t)\,\mathrm{d}t
 &=\left(\frac{t}{y}\right)^{\frac{1-s}{ns}}
   \left(\frac{1-t}{1-y}\right)^{\frac{(n-1)(1-s)}{ns}}
   g(y)\,\mathrm{d}y\\
 &=v^{-\frac{1-s}{ns}}(1-y+y/v)^{-\frac{1-s}{s}}g(y)\,\mathrm{d}y
  =\Phi_v(y)g(y)\,\mathrm{d}y.
 \end{aligned}
\]
Integrating over $(0,1)$ gives (cf.\ Hitczenko and
Letac~\cite[Theorem~2.1]{HL14})
\begin{equation}\label{eq:beta-identity}
 \int_0^1\Phi_v(y)g(y)\,\mathrm{d}y=\int_0^1 g(t)\,\mathrm{d}t=1
 \qquad(v>0).
\end{equation}

For $\Phi\in C([0,1])$, passing to polar coordinates and setting
$t=1-r^2$ and $y=\gamma_{n,s}t^{s/2}$ yields
\begin{equation}\label{eq:moment-density}
 \begin{aligned}
 &\frac{2}{n\omega_n \gamma_{n,s}}\int_D(1-|x|^2)^{(1-s)/2}
           \Phi\big(\gamma_{n,s}(1-|x|^2)^{s/2}\big)\,\mathrm{d}x\\
 &\quad=\frac{2(n-1)\omega_{n-1}}{n\omega_n \gamma_{n,s}}\int_0^1
    \Phi\big(\gamma_{n,s}(1-r^2)^{s/2}\big)(1-r^2)^{\frac{1-s}{2}}r^{n-2}\,\mathrm{d}r\\
 &\quad=\frac{(n-1)\omega_{n-1}}{n\omega_n \gamma_{n,s}}\int_0^1
    \Phi(\gamma_{n,s}t^{s/2})\,t^{\frac{3-s}{2}}(1-t)^{\frac{n-3}{2}}\frac{\mathrm{d}t}{t}\\
 &\quad=\frac{2(n-1)\omega_{n-1}}{ns\omega_n \gamma_{n,s}}\int_0^{\gamma_{n,s}}
    \Phi(y)\left(\frac{y}{\gamma_{n,s}}\right)^{\frac{3-s}{s}}
    \big(1-(y/\gamma_{n,s})^{2/s}\big)^{\frac{n-3}{2}}\frac{\mathrm{d}y}{y}\\
 &\quad=\int_0^1\Phi(y)f(y)\,\mathrm{d}y,
 \end{aligned}
\end{equation}
where
\[
 f(y):=
 \begin{cases}
  \displaystyle\frac{2(n-1)\omega_{n-1}}{ns\omega_n \gamma_{n,s}\,y}
  \left(\frac{y}{\gamma_{n,s}}\right)^{\frac{3-s}{s}}
  \big(1-(y/\gamma_{n,s})^{2/s}\big)^{\frac{n-3}{2}}, &0<y<\gamma_{n,s},\\[6pt]
  0, &\gamma_{n,s}\le y<1.
 \end{cases}
\]
Taking $\Phi\equiv1$ and $\Phi(y)=y$ in \eqref{eq:moment-density}, by
\eqref{eq:weight} and \eqref{eq:hemisphere} we have
\begin{equation}\label{eq:zeroth-moment}
 \int_0^1 f(y)\,\mathrm{d}y
 =\frac{2}{n\omega_n \gamma_{n,s}}\int_D(1-|x|^2)^{(1-s)/2}\,\mathrm{d}x
 =1=\int_0^1 g(y)\,\mathrm{d}y,
\end{equation}
and
\begin{equation}\label{eq:first-moment}
 \begin{aligned}
 \int_0^1 yf(y)\,\mathrm{d}y
 &=\frac{2}{n\omega_n}\int_D\sqrt{1-|x|^2}\,\mathrm{d}x
  =\frac1n=\frac{\mathrm{B}\big(1+\frac{1-s}{ns},\frac{(n-1)(1-s)}{ns}\big)}
        {\mathrm{B}\big(\frac{1-s}{ns},\frac{(n-1)(1-s)}{ns}\big)}
  =\int_0^1 yg(y)\,\mathrm{d}y.
 \end{aligned}
\end{equation}

By \eqref{eq:beta-identity} and \eqref{eq:moment-density}, inequality
\eqref{eq:moment-target} is equivalent to
\[
 \int_0^1\Phi_v(y)f(y)\,\mathrm{d}y
 \le\int_0^1\Phi_v(y)g(y)\,\mathrm{d}y.
\]
We next show that $\{y\in(0,1):f(y)>g(y)\}$ is an interval.
As $y\downarrow0$,
\[
 \frac{f(y)}{g(y)}
 =O\left(y^{\frac{3-s}{s}-\frac{1-s}{ns}}\right)\longrightarrow0,
 \qquad \frac{3-s}{s}-\frac{1-s}{ns}
 =\frac2s+\frac{(n-1)(1-s)}{ns}>0.
\]
Logarithmic differentiation on $(0,\gamma_{n,s})$ gives
\begin{equation}\label{eq:density-derivative}
 \begin{aligned}
 &sy(1-y)\frac{\mathrm{d}}{\mathrm{d}y}\log\frac{f(y)}{g(y)}\\
 &\quad=\left(3-s-\frac{1-s}{n}\right)(1-y)
   +\left(\frac{(n-1)(1-s)}{n}-s\right)y
   -(n-3)\frac{1-y}{(\gamma_{n,s}/y)^{2/s}-1}\\
 &\quad=2+\frac{(n-1)(1-s)}{n}-(2+s)y
   -(n-3)\frac{1-y}{(\gamma_{n,s}/y)^{2/s}-1}.
 \end{aligned}
\end{equation}
For $0<y<\gamma_{n,s}<1$,
\[
 y\big(1-(y/\gamma_{n,s})^{2/s}\big)<1-y^{2/s}
 =\frac2s\int_y^1 t^{2/s-1}\,\mathrm{d}t\le\frac2s(1-y),
\]
and hence
\[
 \frac{\mathrm{d}}{\mathrm{d}y}\log\frac{1-y}{(\gamma_{n,s}/y)^{2/s}-1}
 =\frac{2}{sy\big(1-(y/\gamma_{n,s})^{2/s}\big)}-\frac{1}{1-y}>0.
\]
For $n\ge4$, the right-hand side of \eqref{eq:density-derivative} is
strictly decreasing from a positive value to $-\infty$, so $f/g$
first increases and then decreases, with
$\lim_{y\uparrow\gamma_{n,s}}f(y)/g(y)=0$.

For $n=2,3$, the last term in \eqref{eq:density-derivative} is
nonnegative. By \eqref{eq:weight},
\[
 \gamma_{n,s}<\frac{2\omega_{n-1}}{n\omega_n}
 =\begin{cases}
   2/\pi,& n=2,\\
   1/2,& n=3,
  \end{cases}
\]
so $\gamma_{n,s}<2/3$ in both cases, and therefore
\[
 sy(1-y)\frac{\mathrm{d}}{\mathrm{d}y}\log\frac{f(y)}{g(y)}
 >2-(2+s)y>2-3y>0\qquad(0<y<\gamma_{n,s}).
\]
Since $f=0$ on $[\gamma_{n,s},1)$ and
\[
 \int_0^{\gamma_{n,s}}(f-g)\,\mathrm{d}y
 =1-\int_0^{\gamma_{n,s}}g\,\mathrm{d}y
 =\int_{\gamma_{n,s}}^1 g\,\mathrm{d}y>0,
\]
the ratio $f/g$ exceeds $1$ somewhere in $(0,\gamma_{n,s})$. Hence,
in all dimensions $n\ge2$,
\[
 \{y\in(0,1):f(y)>g(y)\}=(y_1,y_2),\qquad 0<y_1<y_2\le\gamma_{n,s},
\]
with $y_2<\gamma_{n,s}$ for $n\ge4$ and $y_2=\gamma_{n,s}$ for
$n=2,3$.

Thus $g-f$ changes sign twice, in the order $+,-,+$. Since its
zeroth and first moments vanish, we obtain \eqref{eq:moment-target}
by applying the criterion of Karlin and Novikoff~\cite[Lemma~b, p.~1253]{KN63}
to the signed measure $(g-f)\,\mathrm{d}y$ and the convex function $\Phi_v$.
To determine when equality holds, let $\ell$ be the affine function
with $\ell(y_i)=\Phi_v(y_i)$ for $i=1,2$. By \eqref{eq:phi-convexity},
\[
 \Phi_v(y)\le\ell(y)\quad(y_1<y<y_2),\qquad
 \Phi_v(y)\ge\ell(y)\quad(y\in[0,y_1]\cup[y_2,1]).
\]
By \eqref{eq:zeroth-moment} and \eqref{eq:first-moment},
$\int_0^1\ell(f-g)\,\mathrm{d}y=0$. By \eqref{eq:beta-identity} and
\eqref{eq:moment-density},
\[
 \begin{aligned}
 &\frac{2}{n\omega_n \gamma_{n,s}}\int_D(1-|x|^2)^{(1-s)/2}
    \Phi_v\big(\gamma_{n,s}(1-|x|^2)^{s/2}\big)\,\mathrm{d}x-1\\
 &\quad=\int_0^1\Phi_v(y)\big(f(y)-g(y)\big)\,\mathrm{d}y
  =\int_0^1\big(\Phi_v(y)-\ell(y)\big)\big(f(y)-g(y)\big)\,\mathrm{d}y\le0.
 \end{aligned}
\]
If $v\ne1$, strict convexity gives $\Phi_v<\ell$ on $(y_1,y_2)$,
where $f>g$, so \eqref{eq:moment-target} holds with strict inequality.
By \eqref{eq:height-reduction} and \eqref{eq:moment-target}, we
obtain \eqref{eq:height}.

Equality in \eqref{eq:height} with $v>0$ therefore forces $v=1$. Then
$A(x)=(1-|x|^2)^{-s/2}$ and $\Phi_1\equiv1$, so equality in
\eqref{eq:moment-young} yields
\[
 (1-|x|^2)^{-s/2}h(x)=(1-|x|^2)^{(1-s)/2}\qquad\text{for a.e.\ }x\in D,
\]
that is, $|x|^2+h(x)^2=1$ a.e.\ in $D$. Conversely, if
$|x|^2+h(x)^2=1$ a.e.\ in $D$, then $v=1$ by \eqref{eq:hemisphere},
and equality holds in \eqref{eq:height} by \eqref{eq:weight-mass}.
\end{proof}

\subsection{From the radial weight to the spherical integral}

For the height $h$ defined in \eqref{eq:inverse}, by Tonelli's
theorem and \eqref{eq:inverse-id} we have
\begin{equation}\label{eq:weighted-levels}
 \begin{aligned}
 R(0)^{n-1}\int_D wh\,\mathrm{d}x
 &=R(0)^{n-2}\int_0^\infty\int_D
          \mathbf{1}_{\{R(0)h(x)>b\}}w(|x|)\,\mathrm{d}x\,\mathrm{d}b\\
 &=(n-1)\omega_{n-1}R(0)^{n-2}\int_0^\infty
     \int_0^{R(b)/R(0)}v^{n-2}w(v)\,\mathrm{d}v\,\mathrm{d}b.
 \end{aligned}
\end{equation}
We multiply \eqref{eq:meridian} by $Z'(r)/\sqrt{1-r^2}$ and integrate
over $r\in(0,1)$. For each $b$ with $R(b)>0$, \eqref{eq:inverse-id}
gives $b<R(0)h(r)$ if and only if $0<r<R(b)/R(0)$. Matching with
\eqref{eq:weighted-levels} leads to
\[
 R(b)^{n-2}\int_0^{R(b)/R(0)}Z'(r)\,\mathrm{d}r
 =R(0)^{n-2}\int_0^{R(b)/R(0)}v^{n-2}w(v)\,\mathrm{d}v.
\]
Imposing this for every ratio $R(b)/R(0)\in(0,1]$ with $Z(0)=0$ gives
\begin{equation}\label{eq:Z}
 Z(r):=r^{2-n}\int_0^r v^{n-2}w(v)\,\mathrm{d}v\,\, (0<r\le1),\qquad
 (r^{n-2}Z)'=r^{n-2}w\,\,(0<r<1).
\end{equation}
Since $w$ is positive and increasing, $0\le Z(r)\le rw(r)/(n-1)$ on
$(0,1)$, so
\begin{equation}\label{eq:weight-derivative}
 0<\frac{w(r)}{n-1}\le Z'(r)=w(r)-(n-2)\frac{Z(r)}{r}\le w(r)
 \qquad(0<r<1).
\end{equation}
By \eqref{eq:weight} and \eqref{eq:weight-derivative},
\[
 \int_0^1\frac{Z'(r)}{\sqrt{1-r^2}}\,\mathrm{d}r
 \le(1-s)\int_0^1(1-r^2)^{-(1+s)/2}\,\mathrm{d}r<\infty.
\]
Thus $Z$ is absolutely continuous on $[0,1]$ with $Z'\ge0$, so
Tonelli's theorem applies without assuming $wh\in L^1(D)$. By
\eqref{eq:weighted-levels}, \eqref{eq:Z} and \eqref{eq:inverse-id},
\begin{equation}\label{eq:weighted-profile}
 \begin{aligned}
 R(0)^{n-1}\int_D wh\,\mathrm{d}x
 &=(n-1)\omega_{n-1}\int_{\{R>0\}}R(b)^{n-2}
      Z\big(R(b)/R(0)\big)\,\mathrm{d}b\\
 &=(n-1)\omega_{n-1}\int_{\{R>0\}}R(b)^{n-2}
      \int_0^{R(b)/R(0)}Z'(r)\,\mathrm{d}r\,\mathrm{d}b\\
 &=(n-1)\omega_{n-1}\int_0^1 Z'(r)
      \int_0^{R(0)h(r)}R(b)^{n-2}\,\mathrm{d}b\,\mathrm{d}r.
 \end{aligned}
\end{equation}

On the left-hand side of \eqref{eq:meridian}, the weighted integral
depends only on the angle between $\nu$ and $u$. For
$\eta=(\eta',\eta_n)\in\mathbb{S}^{n-1}$, set $x=|\eta'|$,
$y=|\eta_n|$ and define
\begin{equation}\label{eq:phi}
 \varphi(\eta)=\varphi(x,y)
 :=\int_0^1\max\{x\sqrt{1-r^2},ry\}\frac{Z'(r)}{\sqrt{1-r^2}}\,\mathrm{d}r.
\end{equation}
By dominated convergence, $\varphi$ is continuous on $\mathbb{S}^{n-1}$.

\begin{lemma}\label{lem:sphere}
For $\varphi$ and $Z$ defined by \eqref{eq:phi} and \eqref{eq:Z}, we
have
\begin{equation}\label{eq:spherical-average}
 \frac12\int_{\mathbb{S}^{n-1}}\varphi\,\mathrm{d}S
 =\frac{n\omega_n \gamma_{n,s}}{2},
\end{equation}
and
\begin{equation}\label{eq:radial-moment}
 \omega_{n-1}\int_0^1 r^n\frac{Z'(r)}{\sqrt{1-r^2}}\,\mathrm{d}r
 =\frac{(1+(n-1)s)\omega_n \gamma_{n,s}}{2}.
\end{equation}
\end{lemma}

\begin{proof}
Take $E=B$ and $u$ to be the $n$-th coordinate vector, so that
$\nu(\eta)=\eta$ on $\partial B$ and \eqref{eq:ball-radius} holds.
Integrating the equality in \eqref{eq:meridian} against
$Z'(r)/\sqrt{1-r^2}\,\mathrm{d}r$, by \eqref{eq:phi} and
\eqref{eq:weighted-profile} we have
\begin{equation}\label{eq:ball-average}
 \begin{aligned}
 &\frac12\int_{\mathbb{S}^{n-1}}\varphi(\eta)\,\mathrm{d}S(\eta)\\
 &\quad=(n-1)\omega_{n-1}\int_0^1 Z'(r)
     \int_0^{\sqrt{1-r^2}}(1-b^2)^{(n-2)/2}\,\mathrm{d}b\,\mathrm{d}r
   +\omega_{n-1}\int_0^1\frac{r^nZ'(r)}{\sqrt{1-r^2}}\,\mathrm{d}r\\
 &\quad=\int_D w(z)\sqrt{1-|z|^2}\,\mathrm{d}z
   +\omega_{n-1}\int_0^1\frac{r^nZ'(r)}{\sqrt{1-r^2}}\,\mathrm{d}r.
 \end{aligned}
\end{equation}
By \eqref{eq:Z}, \eqref{eq:weight-derivative}, Tonelli's theorem and
$\int_v^1 r(1-r^2)^{-1/2}\,\mathrm{d}r=\sqrt{1-v^2}$,
\begin{equation}\label{eq:radial-reduction}
 \begin{aligned}
 \int_0^1\frac{r^nZ'(r)}{\sqrt{1-r^2}}\,\mathrm{d}r
 &=\int_0^1\frac{r^nw(r)}{\sqrt{1-r^2}}\,\mathrm{d}r
   -(n-2)\int_0^1\frac{r}{\sqrt{1-r^2}}
      \int_0^r v^{n-2}w(v)\,\mathrm{d}v\,\mathrm{d}r\\
 &=\int_0^1\frac{r^nw(r)}{\sqrt{1-r^2}}\,\mathrm{d}r
   -(n-2)\int_0^1 v^{n-2}w(v)\sqrt{1-v^2}\,\mathrm{d}v.
 \end{aligned}
\end{equation}
In polar coordinates,
\begin{equation}\label{eq:polar-weight}
 \int_D w(z)\sqrt{1-|z|^2}\,\mathrm{d}z
 =(n-1)\omega_{n-1}\int_0^1 r^{n-2}w(r)\sqrt{1-r^2}\,\mathrm{d}r.
\end{equation}
By \eqref{eq:ball-average}, \eqref{eq:radial-reduction} and
\eqref{eq:polar-weight}, we obtain
\begin{equation}\label{eq:mean-weight}
 \begin{aligned}
 \frac12\int_{\mathbb{S}^{n-1}}\varphi\,\mathrm{d}S
 &=\omega_{n-1}\int_0^1 r^{n-2}w(r)
     \left(\sqrt{1-r^2}+\frac{r^2}{\sqrt{1-r^2}}\right)\,\mathrm{d}r\\
 &=\omega_{n-1}\int_0^1\frac{r^{n-2}w(r)}{\sqrt{1-r^2}}\,\mathrm{d}r
  =\frac1{n-1}\int_D\frac{w(z)}{\sqrt{1-|z|^2}}\,\mathrm{d}z.
 \end{aligned}
\end{equation}

On $D$,
\[
 \operatorname{div}\big(z(1-|z|^2)^{(1-s)/2}\big)
 =(n-s)(1-|z|^2)^{(1-s)/2}-(1-s)(1-|z|^2)^{-(1+s)/2}.
\]
The flux across $|z|=\rho$ is
$(n-1)\omega_{n-1}\rho^{n-1}(1-\rho^2)^{(1-s)/2}$, which vanishes as
$\rho\uparrow1$. Integrating over $|z|<\rho$ and letting
$\rho\uparrow1$ gives, by \eqref{eq:weight},
\[
 (1-s)\int_D(1-|z|^2)^{-(1+s)/2}\,\mathrm{d}z
 =(n-s)\int_D(1-|z|^2)^{(1-s)/2}\,\mathrm{d}z
 =(n-s)\frac{n\omega_n\gamma_{n,s}}{2}.
\]
Since $\int_D(1-|z|^2)^{-1/2}\,\mathrm{d}z=n\omega_n/2$, by
\eqref{eq:mean-weight} and \eqref{eq:weight} we obtain
\[
 \frac12\int_{\mathbb{S}^{n-1}}\varphi\,\mathrm{d}S
 =\frac1{n-1}\left((n-s)\frac{n\omega_n\gamma_{n,s}}{2}
                 -(1-s)\frac{n\omega_n\gamma_{n,s}}{2}\right)
 =\frac{n\omega_n\gamma_{n,s}}{2},
\]
which gives \eqref{eq:spherical-average}. Finally, by
\eqref{eq:ball-average}, \eqref{eq:spherical-average},
\eqref{eq:weight} and \eqref{eq:weight-mass},
\[
 \begin{aligned}
 \omega_{n-1}\int_0^1\frac{r^nZ'(r)}{\sqrt{1-r^2}}\,\mathrm{d}r
 &=\int_D(1-|z|^2)^{(1-s)/2}\,\mathrm{d}z
   -\int_D w(z)\sqrt{1-|z|^2}\,\mathrm{d}z\\
 &=\frac{(1+(n-1)s)\omega_n\gamma_{n,s}}{2},
 \end{aligned}
\]
which proves \eqref{eq:radial-moment}.
\end{proof}

\section{Proof of the main results}\label{sec:proof}
\subsection{Proof of Theorem~\ref{thm:main}}

\begin{proof}[Proof of Theorem~\ref{thm:main}]
For every $\lambda>0$,
\begin{equation}\label{eq:dilation}
 |\lambda E|=\lambda^n|E|,\qquad
 P(\lambda E)=\lambda^{n-1}P(E),\qquad
 P_s(\lambda E)=\lambda^{n-s}P_s(E),
\end{equation}
so it suffices to prove \eqref{eq:mixed} when $|E|=\omega_n$.

Fix $u\in\mathbb{S}^{n-1}$, and let $R$ and $h$ be as in
\eqref{eq:radius} and \eqref{eq:inverse}. By \eqref{eq:profile-volume},
\begin{equation}\label{eq:direction-volume}
 v=\frac{2}{\omega_n}\int_D h\,\mathrm{d}x
  =\frac{|E|}{\omega_n R(0)^n}=R(0)^{-n},
 \qquad R(0)^{n-s}v^{(1-s)/n}=R(0)^{n-1}.
\end{equation}
Integrating \eqref{eq:meridian} against
$Z'(r)/\sqrt{1-r^2}\,\mathrm{d}r$, by Tonelli's theorem,
\eqref{eq:phi}, \eqref{eq:weighted-profile} and
\eqref{eq:radial-moment} we obtain
\begin{equation}\label{eq:tangent-bound}
 \begin{aligned}
 &\frac12\int_{\mathbb{R}^n}\varphi(|\nu_\perp|,|\nu_u|)\,\mathrm{d}|D\mathbf{1}_E|\\
 &\quad\ge (n-1)\omega_{n-1}\int_0^1 Z'(r)
       \int_0^{R(0)h(r)}R(b)^{n-2}\,\mathrm{d}b\,\mathrm{d}r
       +\omega_{n-1}R(0)^{n-1}\int_0^1\frac{r^nZ'(r)}{\sqrt{1-r^2}}\,\mathrm{d}r\\
 &\quad=R(0)^{n-1}\left(\int_D wh\,\mathrm{d}x+
                   \frac{(1+(n-1)s)\omega_n \gamma_{n,s}}{2}\right).
 \end{aligned}
\end{equation}
Since $\varphi$ is bounded and $P(E)<\infty$, \eqref{eq:tangent-bound}
implies $wh\in L^1(D)$. By \eqref{eq:profile-mellin},
Lemma~\ref{lem:height}, \eqref{eq:direction-volume} and
\eqref{eq:tangent-bound}, we have
\begin{equation}\label{eq:ray}
 \begin{aligned}
 \int_0^\infty A_E(ru)\frac{\,\mathrm{d}r}{r^{1+s}}
 &\le\frac{2^{1-s}}{s(1-s)}R(0)^{n-s}\int_D h^{1-s}\,\mathrm{d}x\\
 &\le\frac{2^{1-s}}{s(1-s)}R(0)^{n-1}
      \left(\int_D wh\,\mathrm{d}x+\frac{(1+(n-1)s)\omega_n \gamma_{n,s}}{2}\right)\\
 &\le\frac{2^{-s}}{s(1-s)}
     \int_{\mathbb{R}^n}\varphi(|\nu_\perp|,|\nu_u|)\,\mathrm{d}|D\mathbf{1}_E|,
 \end{aligned}
\end{equation}
where the second inequality is strict whenever $R(0)\ne1$ by
\eqref{eq:direction-volume} and Lemma~\ref{lem:height}.

The first and last terms in \eqref{eq:ray} are measurable in $u$
since $A_E$ and $\varphi$ are continuous. For every
$e\in\mathbb{S}^{n-1}$, rotational invariance and
\eqref{eq:spherical-average} give
\[
 \int_{\mathbb{S}^{n-1}}\varphi\big(\sqrt{1-(e\cdot u)^2},|e\cdot u|\big)\,\mathrm{d}S(u)
 =\int_{\mathbb{S}^{n-1}}\varphi(|\eta'|,|\eta_n|)\,\mathrm{d}S(\eta)
 =n\omega_n \gamma_{n,s}.
\]
Taking $e=\nu(x)$ for $|D\mathbf{1}_E|$-a.e.\ $x$, by
\eqref{eq:slicing-radial}, \eqref{eq:ray}, Tonelli's theorem and
\eqref{eq:weight} we obtain
\begin{equation}\label{eq:unit-volume}
 \begin{aligned}
 P_s(E)
 &=\int_{\mathbb{S}^{n-1}}\int_0^\infty A_E(ru)\frac{\,\mathrm{d}r}{r^{1+s}}\,\mathrm{d}S(u)\\
 &\le\frac{2^{-s}}{s(1-s)}
     \int_{\mathbb{R}^n}\int_{\mathbb{S}^{n-1}}\varphi(|\nu_\perp|,|\nu_u|)\,\mathrm{d}S(u)\,\mathrm{d}|D\mathbf{1}_E|\\
 &=\frac{2^{-s}n\omega_n \gamma_{n,s}}{s(1-s)}P(E)
  =\frac{P_s(B)}{P(B)}P(E).
 \end{aligned}
\end{equation}

If equality holds in \eqref{eq:unit-volume}, then equality holds in
\eqref{eq:ray} for a.e.\ $u\in\mathbb{S}^{n-1}$, which forces
\( R_u(0)=1\) for a.e. \(u\in\mathbb{S}^{n-1}\).
Projecting the two hemispheres onto $e^\perp$ gives, for every
$e\in\mathbb{S}^{n-1}$,
\[
 \int_{\mathbb{S}^{n-1}}|e\cdot u|\,\mathrm{d}S(u)
 =2\int_{\{z\in e^\perp:\,|z|<1\}}\mathrm{d}z=2\omega_{n-1}.
\]
By Tonelli's theorem and \eqref{eq:limits}, we obtain
\[
 \begin{aligned}
 P(E)
 &=\frac{1}{2\omega_{n-1}}\int_{\mathbb{R}^n}\int_{\mathbb{S}^{n-1}}|\nu(x)\cdot u|\,\mathrm{d}S(u)\,\mathrm{d}|D\mathbf{1}_E|(x)\\
 &=\int_{\mathbb{S}^{n-1}}R_u(0)^{n-1}\,\mathrm{d}S(u)
  =\int_{\mathbb{S}^{n-1}}\mathrm{d}S(u)=n\omega_n=P(B).
 \end{aligned}
\]
Since $|E|=|B|$, the equality case of \eqref{eq:iso} gives
$|E\triangle B(x,1)|=0$ for some $x\in\mathbb{R}^n$.

For a general set with $0<|E|<\infty$, set
$\lambda=(\omega_n/|E|)^{1/n}$. Applying \eqref{eq:unit-volume} to
$\lambda E$, by \eqref{eq:dilation} and \eqref{eq:iso} we have
\[
 \begin{aligned}
 \frac{P_s(E)}{P_s(B)}
 &=\lambda^{s-n}\frac{P_s(\lambda E)}{P_s(B)}
  \le\lambda^{s-n}\frac{P(\lambda E)}{P(B)}
  =\lambda^{s-1}\frac{P(E)}{P(B)}\\
 &=\left(\frac{|E|}{\omega_n}\right)^{(1-s)/n}\frac{P(E)}{P(B)}
  \le\left(\frac{P(E)}{P(B)}\right)^{(1-s)/(n-1)+1}
  =\left(\frac{P(E)}{P(B)}\right)^{(n-s)/(n-1)}.
 \end{aligned}
\]
Equality in either inequality holds if and only if $\lambda E$ agrees
almost everywhere with a translate of $B$. Finally, evaluating
\eqref{eq:mazya} on $B$, by \eqref{eq:ball} we obtain
\[
 \begin{aligned}
 C_{n,s}
 &=\frac{P_s(B)}{P(B)^{(n-s)/(n-1)}}
  =\frac{P_s(B)}{P(B)}(n\omega_n)^{-(1-s)/(n-1)}\\
 &=\frac{2^{1-s}\pi^{(n-1)/2}\Gamma\big(\frac{3-s}{2}\big)}
       {s(1-s)\Gamma\big(\frac{n+2-s}{2}\big)}(n\omega_n)^{-(1-s)/(n-1)}.
 \end{aligned}
\]
This completes the proof.
\end{proof}

\subsection{Proof of Corollary~\ref{cor:bv}}

\begin{proof}[Proof of Corollary~\ref{cor:bv}]

Replacing $f$ by a Borel representative if necessary, if
$|Df|(\mathbb{R}^n)=0$, then $f=0$ a.e.\ since $f\in L^1(\mathbb{R}^n)$.
Otherwise, by homogeneity we assume $|Df|(\mathbb{R}^n)=1$. Set
\[
 E_t:=
 \begin{cases}
  \{x\in\mathbb{R}^n:f(x)>t\}, &t>0,\\
  \{x\in\mathbb{R}^n:f(x)\le t\}, &t<0,\\
  \varnothing, &t=0,
 \end{cases}
 \qquad
 T:=\{t\in\mathbb{R}\setminus\{0\}:0<P(E_t)<\infty\}.
\]
For $t\ne0$, we have $|E_t|\le\|f\|_{L^1(\mathbb{R}^n)}/|t|<\infty$
and $P(E_t)=P(\{f>t\})$, with $t\mapsto P(E_t)$ measurable by taking
a countable dense family of test fields in \eqref{eq:classical}. By
the coarea formula~\cite[Theorem~3.40]{AFP00},
\begin{equation}\label{eq:bv-coarea}
 1=|Df|(\mathbb{R}^n)=\int_{\mathbb{R}} P(\{f>t\})\,\mathrm{d}t
 =\int_{\mathbb{R}\setminus\{0\}}P(E_t)\,\mathrm{d}t
 =\int_T P(E_t)\,\mathrm{d}t.
\end{equation}
By \eqref{eq:bv-coarea} and \eqref{eq:iso}, $|E_t|=0$ for a.e.\
$t\notin T$, and Tonelli's theorem gives
\[
 \int_{\mathbb{R}^n}\int_{\mathbb{R}\setminus T}
 \mathbf{1}_{E_t}(x)\,\mathrm{d}t\,\mathrm{d}x
 =\int_{\mathbb{R}\setminus T}|E_t|\,\mathrm{d}t=0.
\]
Since taking complements at negative levels leaves the absolute
difference of the indicators unchanged, for a.e.\
$(x,y)\in\mathbb{R}^n\times\mathbb{R}^n$ we have
\begin{equation}\label{eq:bv-difference}
 |f(x)-f(y)|
 =\int_{\mathbb{R}}|\mathbf{1}_{\{f>t\}}(x)-\mathbf{1}_{\{f>t\}}(y)|\,\mathrm{d}t
 =\int_T|\mathbf{1}_{E_t}(x)-\mathbf{1}_{E_t}(y)|\,\mathrm{d}t.
\end{equation}

Applying Jensen's inequality with the probability measure
$P(E_t)\,\mathrm{d}t$ on $T$ and using
$|\mathbf{1}_{E_t}(x)-\mathbf{1}_{E_t}(y)|\in\{0,1\}$, we obtain
\begin{equation}\label{eq:jensen}
 \begin{aligned}
 |f(x)-f(y)|^{(n-s)/(n-1)}
 &=\left(\int_T\frac{|\mathbf{1}_{E_t}(x)-\mathbf{1}_{E_t}(y)|}{P(E_t)}
               P(E_t)\,\mathrm{d}t\right)^{(n-s)/(n-1)}\\
 &\le\int_T\left(\frac{|\mathbf{1}_{E_t}(x)-\mathbf{1}_{E_t}(y)|}{P(E_t)}\right)^{(n-s)/(n-1)}
           P(E_t)\,\mathrm{d}t\\
 &=\int_T\frac{|\mathbf{1}_{E_t}(x)-\mathbf{1}_{E_t}(y)|}{P(E_t)^{(1-s)/(n-1)}}\,\mathrm{d}t.
 \end{aligned}
\end{equation}
Since $0<|E_t|<\infty$ for $t\in T$, Theorem~\ref{thm:main} applies
to each $E_t$. By \eqref{eq:jensen}, Tonelli's theorem,
\eqref{eq:perimeter}, \eqref{eq:mazya} and \eqref{eq:bv-coarea}, we
have
\begin{equation}\label{eq:bv-chain}
 \begin{aligned}
 &\iint_{\mathbb{R}^n\times\mathbb{R}^n}\frac{|f(x)-f(y)|^{(n-s)/(n-1)}}{|x-y|^{n+s}}\,\mathrm{d}x\,\mathrm{d}y\\
 &\quad\le\int_T\frac{1}{P(E_t)^{(1-s)/(n-1)}}
     \iint_{\mathbb{R}^n\times\mathbb{R}^n}
     \frac{|\mathbf{1}_{E_t}(x)-\mathbf{1}_{E_t}(y)|}{|x-y|^{n+s}}\,\mathrm{d}x\,\mathrm{d}y\,\mathrm{d}t\\
 &\quad=2\int_T\frac{P_s(E_t)}{P(E_t)^{(1-s)/(n-1)}}\,\mathrm{d}t
  \le2C_{n,s}\int_T P(E_t)\,\mathrm{d}t
  =2C_{n,s},
 \end{aligned}
\end{equation}
which gives \eqref{eq:bv} after rescaling.

If equality holds in \eqref{eq:bv} with $|Df|(\mathbb{R}^n)=1$, then
equality in the second inequality of \eqref{eq:bv-chain} yields
\[
 \int_T\frac{C_{n,s}P(E_t)^{(n-s)/(n-1)}-P_s(E_t)}{P(E_t)^{(1-s)/(n-1)}}\,\mathrm{d}t=0,
\]
so the nonnegative integrand vanishes a.e.\ on $T$. By
Theorem~\ref{thm:main}, $E_t$ agrees with a ball up to a null set for
a.e.\ $t\in T$.

Since $|x-y|^{-n-s}>0$ whenever $x\ne y$, equality in the
first inequality of \eqref{eq:bv-chain} implies equality in
\eqref{eq:jensen} for a.e.\ $(x,y)\in\mathbb{R}^n\times\mathbb{R}^n$.
 By strict convexity of
$v\mapsto v^{(n-s)/(n-1)}$, the integrand in \eqref{eq:jensen} equals
its mean for $P(E_t)\,\mathrm{d}t$-a.e.\ $t$. Since this measure is
equivalent to Lebesgue measure on $T$, by \eqref{eq:bv-difference}
and Fubini's theorem we have, for a.e.\ $t\in T$,
\begin{equation}\label{eq:bv-rigidity}
 \frac{|\mathbf{1}_{E_t}(x)-\mathbf{1}_{E_t}(y)|}{P(E_t)}=|f(x)-f(y)|
 \qquad\text{for a.e.\ }(x,y)\in\mathbb{R}^n\times\mathbb{R}^n.
\end{equation}
By \eqref{eq:bv-coarea}, $|T|>0$. Choose $t\in T$ such that
\eqref{eq:bv-rigidity} holds and $|E_t\triangle B(x_0,r)|=0$.
Applying Fubini's theorem to \eqref{eq:bv-rigidity} on
$E_t\times E_t$ and on
$(\mathbb{R}^n\setminus E_t)\times(\mathbb{R}^n\setminus E_t)$ shows
that $f$ is a.e.\ constant on $E_t$ and on its complement. The latter
constant is $0$ since $f\in L^1(\mathbb{R}^n)$ and $|E_t|<\infty$, so
$f=c\mathbf{1}_{B(x_0,r)}$ a.e.

Conversely, for $f=c\mathbf{1}_{B(x_0,r)}$, by \eqref{eq:dilation}
and \eqref{eq:constant},
\[
 \begin{aligned}
 \iint_{\mathbb{R}^n\times\mathbb{R}^n}\frac{|f(x)-f(y)|^{(n-s)/(n-1)}}{|x-y|^{n+s}}\,\mathrm{d}x\,\mathrm{d}y
 &=2|c|^{(n-s)/(n-1)} r^{n-s}P_s(B)\\
 &=2C_{n,s}\big(|c|r^{n-1}P(B)\big)^{(n-s)/(n-1)}\\
 &=2C_{n,s}|Df|(\mathbb{R}^n)^{(n-s)/(n-1)}.
 \end{aligned}
\]

Finally, the mollifications
$\rho_\epsilon*\mathbf{1}_B\in C_c^\infty(\mathbb{R}^n)$ converge to
$\mathbf{1}_B$ a.e.\ and strictly in
$BV(\mathbb{R}^n)$. By Fatou's lemma, any
constant valid on $C_c^\infty(\mathbb{R}^n)$ also holds for
$\mathbf{1}_B$. Thus the constant is sharp on $C_c^\infty(\mathbb{R}^n)$,
where continuity excludes nonzero extremizers.
\end{proof}

\noindent\textbf{Conflict of interest:} Authors state no conflict of interest.

\noindent\textbf{Data Availability Statement:} Data sharing is not applicable to this article as no
datasets were generated or analysed during the current study.

\noindent\textbf{Acknowledgement.}
G-D.~Li was supported by NSFC (No.~12561019).
The main mathematical ideas and approaches in this article originated from
the authors. Generative AI tools were used as supplementary aids during the exploratory and
manuscript-preparation stages, particularly in refining the presentation and examining technical
details. All mathematical arguments and proofs in the final manuscript were independently verified
and finalized by the authors, who take full responsibility for their correctness.

\providecommand{\href}[2]{#2}
\providecommand{\arxiv}[1]{\href{http://arxiv.org/abs/#1}{arXiv:#1}}
\providecommand{\url}[1]{\texttt{#1}}
\providecommand{\urlprefix}{DOI }
\raggedbottom

\end{document}